\documentclass[12pt,a4paper]{amsart}
\usepackage[a4paper, footskip=0.5in, headheight=0.5in, top=1.25in, bottom=1.25in, right=1in, left=1in]{geometry}

\usepackage{macros}

\definecolor{graphgreen}{RGB}{24,86,63}
\definecolor{graphblue}{RGB}{29,59,89}
\tikzset{
  manuscript graph/.style={line width=.6pt,line cap=round,line join=round,
    font=\fontsize{7}{8.4}\selectfont},
  graph vertex/.style={circle,fill=black,draw=none,inner sep=0pt,outer sep=0pt,
    minimum size=2.16pt},
  graph label/.style={text=gray,inner sep=3pt},
  graph band/.style={draw=#1,opacity=.18,line width=8pt},
  graph guide/.style={draw=#1,dash pattern=on 1.6pt off 2pt,rounded corners=3pt},
  graph spoke/.style={draw=black!75}
}

\title[]{Induced minors, tree-independence number,\\ and even-hole-free layered wheels}

\author{Amir Nikabadi$^{\natural}$}\thanks{$^{\natural}$IT-University of Copenhagen, Denmark (\texttt{amir@itu.dk)}}
\author{Paweł Rzążewski$^{\parallel}$}\thanks{$^{\parallel}$Warsaw University of Technology, Poland (\texttt{pawel.rzazewski@pw.edu.pl}). Supported by the National Science Centre grant 2024/54/E/ST6/00094.}

\date{}

\begin{document}
\pagenumbering{roman}% title page (abstract and contents); its number is not printed

\begin{abstract}
Let $W_{t\times t}$ denote the $t$-by-$t$ hexagonal grid, and let
$K_{t,t}$ denote the complete bipartite graph with both sides of
size $t$. For some fixed positive integer $t$, we construct a
hereditary class of triangle-free graphs, each of which contains
neither $K_{t,t}$ nor $W_{t\times t}$ as an induced minor, while
the class contains graphs with superpolylogarithmic
tree-independence number. 
From our construction, we deduce the following result:

\begin{itemize}

\smallskip

\item We refute the conjecture of Chudnovsky, Codsi, Lokshtanov,
Milanič, and Sivashankar that, for every positive integer $t$,
every graph with no induced minor isomorphic to $K_{t,t}$ or
to $W_{t\times t}$ has polylogarithmic tree-independence number.

\end{itemize}

\medskip

Furthermore, we build an even-hole-free
variant of the \emph{layered wheels} of Chudnovsky and Trotignon,
from which we deduce the following.

\begin{itemize}

\smallskip

\item We answer in the negative a question of Chudnovsky and
Trotignon asking whether every hereditary class of graphs that
is linearly $(\tw,\omega)$-bounded has bounded tree-independence
number.

\smallskip

\item We disprove the conjecture of Hajebi that, for every
positive integer $t$, every even-hole-free graph of sufficiently
large treewidth has an induced subgraph of treewidth $t$ that
is either complete or $K_4$-free.
\end{itemize}
\end{abstract}

\maketitle
\thispagestyle{empty}
\tableofcontents

\clearpage
\pagenumbering{arabic}% page 1 is the first page of the introduction

\section{Introduction}\label{sec:introduction}

\subsection{Background} All graphs have finite vertex sets, no loops,
and no parallel edges. All logarithms are base 2. A \emph{clique} in a graph is a set of pairwise adjacent vertices,
and an \emph{independent set} (or \emph{stable set}) is a set of pairwise
nonadjacent vertices. The maximum number of vertices in a clique
(resp.\ independent set) in a graph $G$ is denoted by $\omega(G)$
(resp.\ $\alpha(G)$). For a graph $G$, we denote the treewidth of $G$ by
$\tw(G)$ and the pathwidth of $G$ by $\pw(G)$. For the definitions of
\emph{treewidth} and \emph{pathwidth}, we refer the reader
to~\cite{diestel2017graph}.
The \emph{tree-independence number} of a graph $G$, denoted by $\ta(G)$,
is the minimum $c \in \mathbb{N}$ such that $G$ admits a tree decomposition whose
bags induce subgraphs with no independent set on $c+1$ vertices~\cite{yolov2018minor, dallard2024treewidthII}.
Given graph parameters $\mathsf{p}$ and $\mathsf{q}$, we say that a graph class
$\cG$ is \emph{$(\mathsf{p},\mathsf{q})$-bounded} if there is a nondecreasing
function $g$ such that $\mathsf{p}(H)\le g(\mathsf{q}(H))$ for every nonempty
induced subgraph $H$ of every graph $G\in\cG$; it is \textit{polynomially $(\mathsf{p},\mathsf{q})$-bounded} if $g$ can be chosen to be a polynomial.
Similarly, we say that \emph{$\cG$ has bounded $\mathsf{p}$} if there exists an integer $c$ such that $\mathsf{p}(H) \leq c$ for every nonempty induced subgraph
$H$ of every graph $G\in\cG$.

Over the past few years, much attention has been directed to understanding the behavior of tree-decomposition-based graph parameters in the context of induced subgraphs~\cite{Chudnovsky2026Inducedseed,chs,chudnovsky2026PC, chudnovsky2025tree, nikabadi2026inducedII, nikabadi2026inducedIII, nikabadi2026inducedIV},
and more recently induced minors~\cite{nikabadi, chs, bdh, chmw, CHKTW}. Among them, treewidth and tree-independence number have gained a lot of attention.
%ta-series.tw-series.N.NW.
For the latter, the goal is to understand precisely which induced-minor-closed classes have bounded tree-independence number. The analogous question of which induced-subgraph-closed classes have bounded treewidth is known to lack a nice
answer~\cite{ABBT}.

\paragraph{Tree-independence, treewidth, and induced minors}
Instead of studying graph classes of bounded treewidth (resp.\ bounded tree-independence number), we can be more generous and ask
whether, given a graph class $\cC$, there exists a slow-growing function $f_{\cC}$ such that
for every graph $G \in \cC$, $\tw(G) < f_{\cC}(|V(G)|)$ (resp.\ $\ta(G) < f_{\cC}(|V(G)|)$). In particular, the following was proposed:

\begin{conjecture}[Chudnovsky, Codsi, Lokshtanov, Milanič, and Sivashankar~{\cite[Conjecture~1.5]{chudnovsky2025tree}}]\label{conj:polyta}
For every positive integer $t$, there is an integer $d = d(t)$ such that for every $n \geq 2$,
every $n$-vertex graph with no induced minor isomorphic to $K_{t,t}$ or to $W_{t\times t}$ has tree-independence number
at most $\log^{d}n$.
\end{conjecture}

Let $\cC_t$ be the class of graphs with neither $K_{t,t}$ nor
$W_{t,t}$ as an induced minor. The following treewidth analogue
of~\cref{conj:polyta} for graphs with no large clique was stated
in~\cite{ccfl}.

\begin{conjecture}[Chudnovsky, Codsi, Fischer, and Lokshtanov~{\cite[Conjecture~1.1]{ccfl}}]\label{conj:ccfl}
For every positive integer $t$, there is an integer $d = d(t)$ such that
every $n$-vertex $K_t$-free graph in $\cC_t$ has treewidth at most $\log^{d}n$.
\end{conjecture}

The two conjectures are closely related. Every graph $G$ satisfies
$\ta(G)\le\tw(G)+1$. Conversely, by Ramsey's theorem, a $K_t$-free graph
with no independent set of size $a+1$ has fewer than $(a+1)^{t-1}$
vertices, so every $K_t$-free graph $G$ satisfies
$\tw(G)<(\ta(G)+1)^{t-1}$. Hence, for every fixed $t$,
\cref{conj:ccfl} is equivalent, up to the value of $d$, to the
restriction of \cref{conj:polyta} to $K_t$-free graphs.
In particular, \cref{conj:polyta} implies \cref{conj:ccfl}, and every
counterexample to \cref{conj:ccfl} is also a counterexample
to \cref{conj:polyta}.

Several steps have been taken
towards resolving~\cref{conj:polyta,conj:ccfl}
(see, for instance,~\cite{ccfl,chudnovsky2025treewidth}).
In particular, Chudnovsky, Codsi, Fischer, and
Lokshtanov~\cite[Theorem~1.2]{ccfl} proved that every $n$-vertex
$K_t$-free graph in $\cC_t$ has treewidth at most
$2^{c\log^{1-\varepsilon}n}$, where $c>0$ and $\varepsilon>0$ depend only
on $t$. Most recently, Chudnovsky, Codsi, Ajaykrishnan, and
Lokshtanov~\cite[Theorem~1.2]{chudnovskytree} proved a bound of the same
form on the tree-independence number of all graphs in $\cC_t$. Both bounds
are subpolynomial in $n$.

\paragraph{Treewidth and clique number}
For a graph $G$, it is known that $\ta(G)\leq 1$ if and only if $G$ is
chordal~\cite[Theorem~3.3]{dallard2024treewidthII}.
Also, by Ramsey's theorem, every hereditary class of graphs with bounded
tree-independence number is $(\tw,\omega)$-bounded
(see~\cite[Lemma~3.2]{dallard2024treewidthII}).
Dallard, Milani\v{c}, and \v{S}torgel conjectured the converse.

\begin{conjecture}[Dallard, Milani\v{c}, and \v{S}torgel~{\cite[Conjecture~8.5]{DBLP:journals/jctb/DallardMS24a}}]\label{conj:ta}
Let $\cC$ be a hereditary graph class. Then $\cC$ is
$(\tw,\omega)$-bounded if and only if $\cC$ has bounded
tree-independence number.
\end{conjecture}

Chudnovsky and Trotignon~\cite[Theorem~5.2]{ct}
refuted~\cref{conj:ta} using a variant of the layered wheels
of Sintiari and Trotignon~\cite{st} (see also~\cite{nikabadi} for the \textit{pathwidth} analouge of~\cref{conj:ta}). However, their counterexample for~\cref{conj:ta}, required the class to be $(\tw, \omega)$-bounded by a \textit{super-linear function}. Hence, they posed the following question:

\begin{question}[Chudnovsky and
Trotignon~\cite[Question 1.6]{ct}]\label{ques:linear-twomega}
Does every hereditary class of graph $\cC$ such that for some
constant $c$, every graph $G \in \cC$ satifisfies $\tw(G) \leq c\cdot \omega(G)$, has bounded tree-independence number?
\end{question}

Moreover, Chudnovsky and
Trotignon~\cite{ct} posed as an open problem whether there exists an even-hole-free variant of their construction, which, if it exists, could be used to disprove the following conjecture of Hajebi: 

\begin{conjecture}[Hajebi~\cite[Conjecture~1.13]{HajebiEHF}]\label{ques:EHfreeK4}
For every $t \geq 1$, every even-hole-free
graph of large enough treewidth has an induced subgraph of treewidth $t$ which
is either complete or $K_4$-free.
\end{conjecture}

\subsection{Our results}
We refute~\cref{conj:polyta,conj:ccfl,ques:EHfreeK4}, and we
answer~\cref{ques:linear-twomega} in the negative.

\paragraph{Tree-independence, treewidth, and induced minors}
We construct triangle-free graphs that belong to $\cC_t$ for every
sufficiently large $t$, but whose tree-independence number is
superpolylogarithmic in their number of vertices. More precisely, we prove
the following.

\begin{restatable}{theorem}{mainthm}\label{thm:main}
There exist a constant $c_{\ref{thm:main}}\in\mathbb N$ and triangle-free
graphs $G_1,G_2,\ldots$ such that $G_h\in\cC_t$ for all $h\in\mathbb N$ and
all integers $t\ge c_{\ref{thm:main}}$, the orders $n_h=|V(G_h)|$ tend to
infinity, and
\[
 \ta(G_h)=\Theta\bigl(2^{\sqrt{2\log n_h}}\bigr)\qquad\text{as }h\to\infty.
\]
\end{restatable}

As $2^{\sqrt{2\log n}}$ grows faster than every power of $\log n$,
\cref{thm:main} refutes~\cref{conj:polyta}. Since the graphs $G_h$ are
triangle-free and $\ta(G)\le\tw(G)+1$ for every graph $G$, it also
refutes~\cref{conj:ccfl}.

\begin{restatable}{corollary}{ccflcor}\label{cor:ccfl}
For every integer $t\ge\max\{3,c_{\ref{thm:main}}\}$ and every $d\in\mathbb N\setminus\{0\}$, the class
$\cC_t$ contains $K_t$-free graphs $G$ of arbitrarily large order satisfying
$\tw(G)>(\log |V(G)|)^d$.
\end{restatable}

Thus, for every $t\ge c_{\ref{thm:main}}$, the class $\cC_t$ contains
arbitrarily large $n$-vertex graphs with tree-independence number
$2^{\Omega(\sqrt{\log n})}$. On the other hand, by the result
of~\cite{chudnovskytree} mentioned above, every $n$-vertex graph in
$\cC_t$ has tree-independence number at most $2^{c\log^{1-\varepsilon}n}$.
Since the graphs $G_h$ are triangle-free, for
$t\ge\max\{3,c_{\ref{thm:main}}\}$ the same lower bound holds for the
treewidth of $K_t$-free graphs in $\cC_t$, for which~\cite{ccfl} gives an
upper bound of the same form. By the upper bound in~\cref{thm:main}, the
graphs $G_h$ give no better lower bound on tree-independence number. It
would be interesting to narrow the gap between these bounds.

\paragraph{Treewidth and clique number}
We construct an even-hole-free variant of the layered wheels of Chudnovsky
and Trotignon, which answers their open problem mentioned above. Our
construction associates with every integer $n\ge1$ and every slow function
$f$ a graph $\cE_n(f)$, whose vertex set is partitioned into $n$ layers.
Two particular choices of $f$, denoted by $f_*$ and $f_4$, yield
counterexamples to~\cref{ques:linear-twomega} and~\cref{ques:EHfreeK4},
respectively. We define slow functions, $f_*$ and $f_4$, and outline the
construction in~\cref{sec:overviewofcons}; the details are given
in~\cref{sec:lw}.

\begin{restatable}{theorem}{refutionofthetwo}\label{thm:lw}
For every integer $n\ge1$ and every slow function $f$, the graph
$\cE_n(f)$ is even-hole-free. Moreover, there exists a constant
$c=c_{\ref{thm:lw}}\in\mathbb N$ such that the following hold.
\begin{enumerate}[label=\textup{(\roman*)},leftmargin=2em,itemsep=.5ex]
\item The hereditary closure $\cC$ of $\{\cE_n(f_*):n\ge1\}$ has
unbounded tree-independence number, and $\tw(H)\le c\,\omega(H)$
for every $H\in\cC$. More precisely, for every $n\ge1$,
$c^{-1}\log(n+1)\le\ta(\cE_n(f_*))\le c\log(n+1).$
\item For every $n\ge1$, the graph $G=\cE_n(f_4)$ satisfies
$\omega(G)\le4$ and $\tw(G)\ge n-1$, while $\tw(H)\le c$
for every $K_4$-free induced subgraph $H$ of $G$.
\end{enumerate}
\end{restatable}

By~\cref{thm:lw}\textup{(i)}, the hereditary closure of
$\{\cE_n(f_*):n\ge1\}$ has unbounded tree-independence number, even though
$\tw(H)\le c_{\ref{thm:lw}}\,\omega(H)$ for each of its graphs $H$. This
answers~\cref{ques:linear-twomega} in the negative and shows
that~\cref{conj:ta} fails even for classes of even-hole-free graphs that
are $(\tw,\omega)$-bounded by a linear function.
By~\cref{thm:lw}\textup{(ii)}, the even-hole-free graphs $\cE_n(f_4)$ have
unbounded treewidth, whereas each of their complete or $K_4$-free induced
subgraphs has treewidth at most $\max\{3,c_{\ref{thm:lw}}\}$. This
refutes~\cref{ques:EHfreeK4}.

Chudnovsky, Hatzel, Korhonen, Trotignon, and Wiederrecht~\cite{CHKTW}
asked whether some even-hole-free layered wheel of Sintiari and
Trotignon~\cite{st} contains $K_{3,3}$ as an induced minor. The layers of
those wheels are paths. For our variant, whose layers are cycles, we show
in~\cref{subsec:lw-planar} that, for every slow function $f$ and every
$n\ge1$, every bipartite induced minor of $\cE_n(f)$ is planar; in
particular, $K_{3,3}$ is not an induced minor of $\cE_n(f)$.

\subsection{Overview of the constructions}\label{sec:overviewofcons}
We now outline both constructions; the details are given
in~\cref{sec:construction,sec:lw}.

\begin{figure}[t]
\centering

\begin{tikzpicture}[manuscript graph,x=1bp,y=1bp, scale=0.9]
  \def\introcycle#1#2#3{%
    \pgfmathsetmacro{\irx}{9+8*(#1-1)}
    \pgfmathsetmacro{\iry}{10+18*(#1-1)}
    \pgfmathsetmacro{\ih}{\iry+7}
    \coordinate (im#1) at ({-100-\irx},{#1==1 ? -7 : 7});
    \coordinate (ip#1) at ({100+\irx},{#1==4 ? -7 : 7});
    \draw[#2] (im#1)--({-100-\irx},7)
      arc[start angle=180,end angle=90,x radius=\irx bp,y radius=\iry bp]
      --(100,\ih)
      arc[start angle=90,end angle=0,x radius=\irx bp,y radius=\iry bp]
      --(ip#1);
    \draw[#3] (im#1)--({-100-\irx},-7)
      arc[start angle=180,end angle=270,x radius=\irx bp,y radius=\iry bp]
      --(100,-\ih)
      arc[start angle=270,end angle=360,x radius=\irx bp,y radius=\iry bp]
      --(ip#1);}

  \def\introcopy#1#2#3#4#5#6{%
    \foreach \lowerindex in {1,3}{
      \foreach \off in {-1,1}{
        \ifnum#1=\lowerindex\relax
          \ifnum#6=1\relax
            \draw[black!35,dash pattern=on 1.6pt off 1.8pt]
              ({#2+\off*#3},{#4+(\lowerindex-1)*#5})--++(0,#5);
          \fi
        \else
          \draw[draw=\spokeink] ({#2+\off*#3},{#4+(\lowerindex-1)*#5})--++(0,#5);
        \fi
      }
    }
    \foreach \ii in {1,...,4}{
      \ifnum\ii=2\relax\colorlet{introink}{graphgreen}\else\colorlet{introink}{\vertexink}\fi
      \foreach \off in {-2,...,2}
        \node[graph vertex,fill=introink] at ({#2+\off*#3},{#4+(\ii-1)*#5}) {};
    }}

  \def\introstar#1#2#3#4#5#6{%
    \coordinate (ia#1) at (#2,{#4+(#1-1)*#5});
    \ifnum#6=1\relax
      \colorlet{starink}{graphblue}
      \begin{scope}[transparency group,opacity=.18]
        \foreach \ii in {1,...,4}{
          \ifnum\ii=#1\relax\else
            \draw[graphblue,line width=5.2pt] (ia#1)--(#3,{#4+(\ii-1)*#5});
          \fi
        }
      \end{scope}
    \else
      \colorlet{starink}{\spokeink}
    \fi
    \foreach \ii in {1,...,4}{
      \ifnum\ii=#1\relax\else
        \draw[starink] (ia#1)--(#3,{#4+(\ii-1)*#5});
        \ifnum#6=1\relax\colorlet{introink}{graphblue}\else
          \ifnum\ii=2\relax\colorlet{introink}{graphgreen}\else\colorlet{introink}{\vertexink}\fi
        \fi
        \node[graph vertex,fill=introink] at (#3,{#4+(\ii-1)*#5}) {};
      \fi
    }
    \ifnum#6=1\relax\colorlet{introink}{graphblue}\else
      \ifnum#1=2\relax\colorlet{introink}{graphgreen}\else\colorlet{introink}{\vertexink}\fi
    \fi
    \node[graph vertex,fill=introink] at (ia#1) {};}

  \begin{scope}[shift={(95,0)}]
    \begin{scope}[transparency group,opacity=.18]
      \introcycle{2}{graphgreen,line width=8pt}{graphgreen,line width=8pt}
    \end{scope}
    \foreach \ii in {1,3,4}{\introcycle{\ii}{black!65}{black!35}}
    \introcycle{2}{graphgreen}{graphgreen}
    \foreach \ii in {2,3,4}{\draw[graph spoke] (im1)--(im\ii);}
    \foreach \ii in {1,2,3}{\draw[graph spoke] (ip4)--(ip\ii);}
    \foreach \ii in {1,...,4}{
      \ifnum\ii=2\relax\colorlet{foldink}{graphgreen}\else\colorlet{foldink}{black}\fi
      \node[graph vertex,fill=foldink] at (im\ii) {};
      \node[graph vertex,fill=foldink] at (ip\ii) {};
    }
    \foreach \sgn/\vertexink/\spokeink/\accentstar in {1/black!75/black!60/1,-1/black!35/black!35/0}{
      \begin{scope}[yscale=\sgn]
        \foreach \d in {0,...,4}{
          \introcopy{\d}{44*(\d-2)}{5.5}{17}{18}{0}
        }
        \introstar{1}{-72}{-60}{17}{18}{0}
        \introstar{2}{-28}{-16}{17}{18}{\accentstar}
        \introstar{3}{28}{16}{17}{18}{0}
        \introstar{4}{72}{60}{17}{18}{0}
      \end{scope}
    }
    \draw[graph guide=graphblue] (-74.6,11.3) rectangle (30.6,76.8);
    \coordinate (detailframe) at (-74.6,74.4);
    \foreach \ii/\pos in {1/-66,3/22,4/66}
      \node[above,graph label,inner sep=7.8pt] at (\pos,71) {$a_\ii$};
    \node[above,text=graphblue,inner sep=7.8pt] at (-22,71) {$a_2$};
    \node[right,graph label] at (im1) {$w_1^-$};
    \node[right,graph label] at (ip4) {$w_4^+$};
    \node[below,graph label] at (86,17) {$L_1$};
    \node[above right,graph label] at (106,68) {$L_4$};
    \node[above,text=graphgreen,inner sep=5pt] at (44,35) {$L_2$};
  \end{scope}

  \begin{scope}[shift={(-143,0)}]
    \coordinate (enlargement) at (49,68);
    \def\spokeink{black!75}\def\vertexink{black}
    \foreach \ii in {1,2,3,4}{
      \pgfmathsetmacro{\iy}{34*\ii-85}
      \draw[black!35] (-86,\iy)--(86,\iy);
      \ifnum\ii=2\relax
        \draw[graph band=graphgreen] (-64,\iy)--(64,\iy);
        \draw[graphgreen] (-64,\iy)--(64,\iy);
        \node[left,text=graphgreen,inner sep=3pt] at (-86,\iy) {$L_2$};
      \else
        \draw[black] ({\ii==1 ? -78 : -64},\iy)--({\ii==3 ? 78 : 64},\iy);
        \node[left,graph label] at (-86,\iy) {$L_\ii$};
      \fi
    }
    \introcopy{1}{-36}{9}{-51}{34}{1}
    \introcopy{2}{36}{9}{-51}{34}{1}
    \introstar{1}{-78}{-64}{-51}{34}{0}
    \introstar{2}{-9}{9}{-51}{34}{1}
    \introstar{3}{78}{64}{-51}{34}{0}
    \node[above,graph label,inner sep=7pt] at (-70,51) {$a_1$};
    \node[above,text=graphblue,inner sep=7pt] at (0,51) {$a_2$};
    \node[above,graph label,inner sep=7pt] at (70,51) {$a_3$};
    \node[text=graphblue,inner sep=1pt] at (-17.8,-26.2) {$a_{2,2}$};
    \foreach \d/\pos in {1/-36,2/36}{
      \draw[graphgreen,line width=.45pt] ({\pos-18},-55)--++(0,-3)--++(36,0)--++(0,3);
      \node[below,text=graphgreen,inner sep=1.5pt] at (\pos,-58) {$Q^\d$};
    }
  \end{scope}
  \draw[graphblue,line width=.7pt,-latex] (detailframe)
    .. controls (-11,89) and (-59,84) .. (enlargement);
\end{tikzpicture}

\caption{Left: Copies of $Q^1$ and $Q^2$,
together with the stars at $a_1,a_2,a_3$. Dashed lines indicate omitted spokes. Right: the graph $G_2$ with $L_2$ (in green) and the star
centered at $a_{2,2}$ (in blue).}\label{fig:ingredients}
\end{figure}
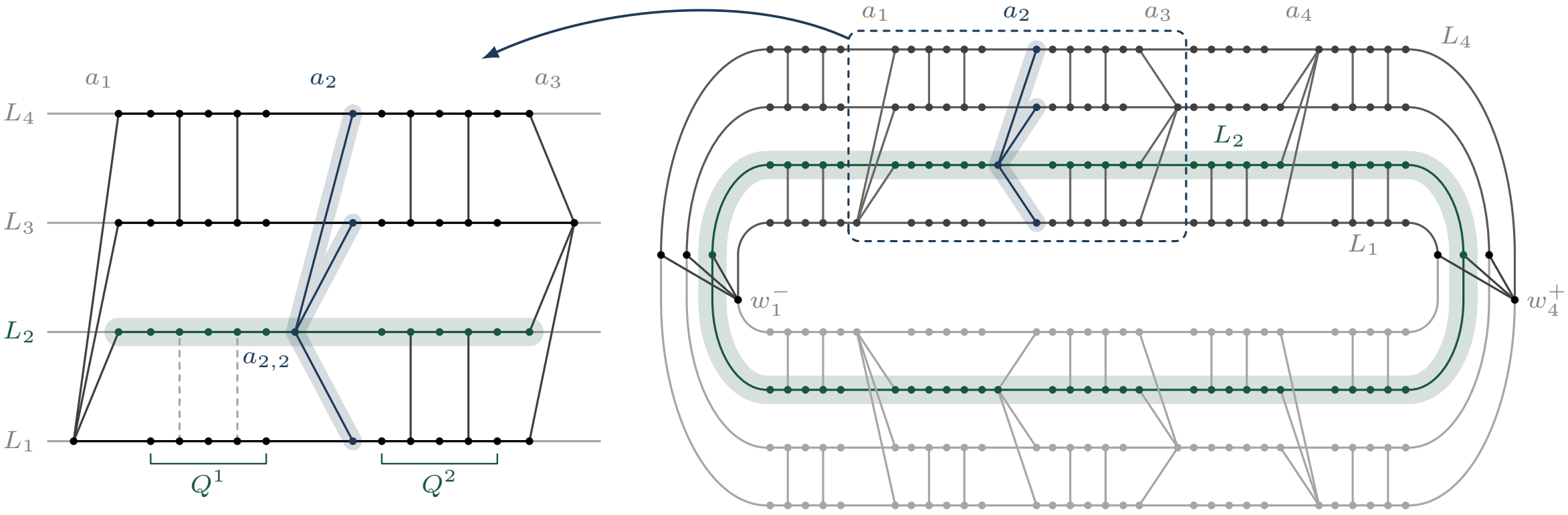

\paragraph{The graphs $G_h$}
Fix an integer $h\ge 0$ and let $k=2^h$. Our construction of $G_h$ is based on three
main ingredients (see Figure~\ref{fig:ingredients}).

\begin{itemize}[style=sameline,leftmargin=4.2em,labelwidth=3.65em,
  labelsep=.55em,align=left,topsep=.8ex,itemsep=.9ex,parsep=0pt]
\item[\textit{Layers:}]
The vertex set of $G_h$ is partitioned into $k$ induced cycles
$L_1,\ldots,L_k$, called \emph{layers}. Let $Q(0)$ be a single vertex.
For $h\ge 1$, let $Q(h)=Q^0a_1Q^1\cdots a_kQ^k$, where $Q^0,\ldots,Q^k$
are disjoint ordered copies of $Q(h-1)$ and $a_1,\ldots,a_k$ are new vertices.
Each $L_i$ consists of two disjoint copies of $Q(h)$ and two \emph{folding
vertices} $w_i^-,w_i^+$ adjacent to both left ends and both right ends,
respectively. If $h=0$, we stop here.
\item[\textit{Stars:}]
The left and right folding vertices induce stars centered at $w_1^-$ and
$w_k^+$, respectively. For each $s\in\{1,\ldots,k\}$, the copies of $a_s$
form two columns, each meeting every layer in one vertex. On each column
we add a star centered at its vertex in $L_s$.
\item[\textit{Spokes:}]
The edges between distinct layers are called \emph{spokes}. We obtain the
remaining spokes by copying those of $G_{h-1}$ that avoid its folding
vertices, separately in the first $k/2$ and the last $k/2$ layers. For $i<j$
in the same half, we copy the corresponding spokes between $L_i$ and $L_j$
in $Q^d$ precisely when $d<i$ or $d\ge j$.
\end{itemize}

Since the stars on the columns join every two layers, the Helly property
implies that every tree decomposition of $G_h$ has a bag that meets every
layer. As the spokes form a forest, such a bag contains an independent set
of size $k/2$, which gives the lower bound in~\cref{thm:main}. Conversely,
$G_h$ has a path decomposition in which every bag meets each layer in at
most four vertices, which gives the upper bound. In~\cref{sec:wall-bicliques}
we show that $G_h$ has no large wall or biclique as an induced minor.

\paragraph{Even-hole-free layered wheels}
Following Chudnovsky and Trotignon~\cite{ct}, we say that a function $f$
from the positive integers to the positive integers is \emph{slow} if
$f(i)=i$ for $i\in[3]$ and $f(i)\le f(i+1)\le f(i)+1$ for every $i\ge1$.
Fix an integer $n\ge1$ and a slow function $f$. The graph $\cE_n(f)$ is
built one layer at a time from the following ingredients (see
Figure~\ref{fig:lw-overview}).

\begin{itemize}[style=sameline,leftmargin=4.2em,labelwidth=3.65em,
  labelsep=.55em,align=left,topsep=.8ex,itemsep=.9ex,parsep=0pt]
\item[\textit{Layers:}]
The vertex set of $\cE_n(f)$ is partitioned into $n$ induced cycles
$L_1,\ldots,L_n$, called \emph{layers}, and $L_1$ has length five. For
$u\in V(L_i)$, let $A(u)$ be the set of neighbors of $u$ in
$L_1,\ldots,L_{i-1}$ and let $C(u)=A(u)\cup\{u\}$. The construction
ensures that $C(u)$ is a clique of size at most $\max\{4,f(i)\}$.
\item[\textit{Cliques:}]
For each $u\in V(L_i)$, we add to $L_{i+1}$ a sequence of new vertices $x$
whose sets $A(x)$ are subsets of $C(u)$ covering $C(u)$. If
$|C(u)|<\max\{4,f(i+1)\}$, then one of these sets is $C(u)$. Otherwise,
for every $z\in C(u)$, including $z=u$, one of them is $C(u)\setminus\{z\}$.
\item[\textit{Edges:}]
For each edge of $L_i$, we add to $L_{i+1}$ two new vertices whose
neighbors in $L_1,\ldots,L_i$ are exactly the ends of this edge.
\item[\textit{Paths:}]
We join the new vertices into the cycle $L_{i+1}$, in the order given by
$L_i$, by paths of length two or three whose internal vertices have no
neighbors in $L_1,\ldots,L_i$. Such a path has length three if and only if
its ends have a common neighbor in $L_1,\ldots,L_i$.
\end{itemize}

In particular, the neighbors of every vertex in the preceding layers form a
clique, whereas the spokes of $G_h$ form a forest. Compared with the
layered wheels of Chudnovsky and Trotignon~\cite{ct}, the main changes are
the vertices added for layer edges, the lengths of the joining paths, and
the fact that, when $|C(u)|=\max\{4,f(i+1)\}$, we may omit any vertex of
$C(u)$, including $u$ itself. The two common neighbors of each layer edge
and the lengths of the joining paths are used to exclude even holes
(see~\cref{subsec:lw-holes}).

Contracting the layers gives a $K_n$ minor, so $\tw(\cE_n(f))\ge n-1$.
For~\cref{thm:lw}\textup{(i)} we use the slow function
$f_*(i)=i-\lfloor i/4\rfloor$, so that $\max\{4,f_*(i)\}$ grows linearly
in $i$, and for~\cref{thm:lw}\textup{(ii)} we use the slow function
$f_4=\min\{4,f_*\}$, so that every clique $C(u)$ has at most four vertices.
The upper bounds in~\cref{thm:lw} come from tree decompositions obtained
from an auxiliary plane graph (see~\cref{subsec:lw-tree}). The lower bound
on tree-independence number comes from a separation argument that uses the
two common neighbors of layer edges to follow a separator through
consecutive layers (see~\cref{subsec:lw-separation}).

\subsection{Organization of the paper.}
In~\cref{sec:prelim}, we set up definitions and notation. In~\cref{sec:construction}, we provide our construction for refuting~\cref{conj:polyta}. In~\cref{sec:wall-bicliques}, we prove two lemmas for excluding walls and bicliques as induced minors. In~\cref{sec:mainproof}, we prove~\cref{thm:main}. In~\cref{sec:lw}, we provide our second construction, an even-hole-free variant of the layered wheels of Chudnovsky and Trotignon, and we prove~\cref{thm:lw}, which gives a negative answer to~\cref{ques:linear-twomega} and refutes~\cref{ques:EHfreeK4}. In~\cref{subsec:lw-planar}, we prove that every bipartite induced minor of our even-hole-free layered wheel construction is planar.
\section{Preliminaries}\label{sec:prelim}
We write $\mathbb{N}$ for the set of positive integers. For every $n \in \mathbb{N}$, we write $[n]$ for the set of all positive integers no greater than $n$. For a set $X$, by $2^X$ we denote the family
of all subsets of $X$, and by $X\choose k$ we denote the
family of all $k$-subsets of $X$, where $k\in\mathbb{N}\cup\{0\}$.

Let $G$ be a graph with vertex set $V(G)$
and edge set $E(G)$. For $X\subseteq V(G)$, we denote the
subgraph of $G$ \emph{induced by $X$} by $G[X]$, that is,
$G[X]=(X,\{uv\mid u,v\in X\mbox{ and }uv\in E(G)\})$.
We write $G-X$ for $G[V(G)\setminus X]$, also denoted by
$G\setminus X$. For $v\in V(G)$, we write $G-v$ for $G-\{v\}$.
By $N_G(v)$ we denote the set of neighbors of a vertex $v$ in
$G$, and we use $N_G[v]$ for $N_G(v)\cup\{v\}$. For
$X\subseteq V(G)$, we define
\[
 N_G[X]=\bigcup_{v\in X}N_G[v],\quad N_G(X)=N_G[X]\setminus X.
\]
For $Y\subseteq V(G)$, we write $N_Y(X)=Y\cap N_G(X)$.
We omit braces around singletons and the subscript $G$ when
the meaning is clear.
Two disjoint sets $X,Y\subseteq V(G)$ are \emph{complete} to
each other if every vertex in $X$ is adjacent to every vertex
in $Y$. Two sets are \emph{anticomplete} if they are disjoint
and there is no edge between them. They \emph{touch} if they
are not anticomplete. Analogously, we say that a vertex is
complete or anticomplete to a set by considering its singleton.

 By $\alpha(G)$ and $\omega(G)$ we denote, respectively, the sizes
of a largest independent set and a largest clique in $G$. We
also call an independent set a \emph{stable set}. When it does
not lead to confusion, we identify induced subgraphs with their
vertex sets. For example, for $X\subseteq V(G)$, we write
$\alpha(X)$ for $\alpha(G[X])$. For a family $\cF$ of vertex
sets, we write $V(\cF)=\bigcup_{F\in\cF}F$. We use the same
notation for families of induced subgraphs, viewed as vertex sets.
A graph is \emph{$H$-free} if it has no induced subgraph
isomorphic to $H$. For a family $\cH$ of graphs, a graph is
\emph{$\cH$-free} if it is $H$-free for every $H\in\cH$.

 Let $\cF$ be a family of nonempty vertex sets in $G$. A
\emph{hitting set} for $\cF$ is a set $S\subseteq V(G)$ such
that $S\cap Y\ne\varnothing$ for every $Y\in\cF$. 

 Given a graph $H$, we say $G$ has an \textit{induced minor isomorphic to $H$} if there are pairwise
disjoint connected induced subgraphs $(G_v \colon v \in V(H))$ of $G$, called the \textit{branch sets},
such that for all distinct $u, v \in V(H)$, we have $uv \in E(H)$ if and only if $G_u, G_v \subseteq V(G)$
are not anticomplete in $G$.

 For $t\in\mathbb N$, let $W_{t,t}$ (or $W_{t\times t}$) be the $t$-by-$t$ hexagonal wall and $K_{t,t}$ the
complete bipartite graph with $t$ vertices in each part.
Following the series \emph{Induced subgraphs and tree
decompositions}~\cite{chs},
we define \emph{constellation} as follows.

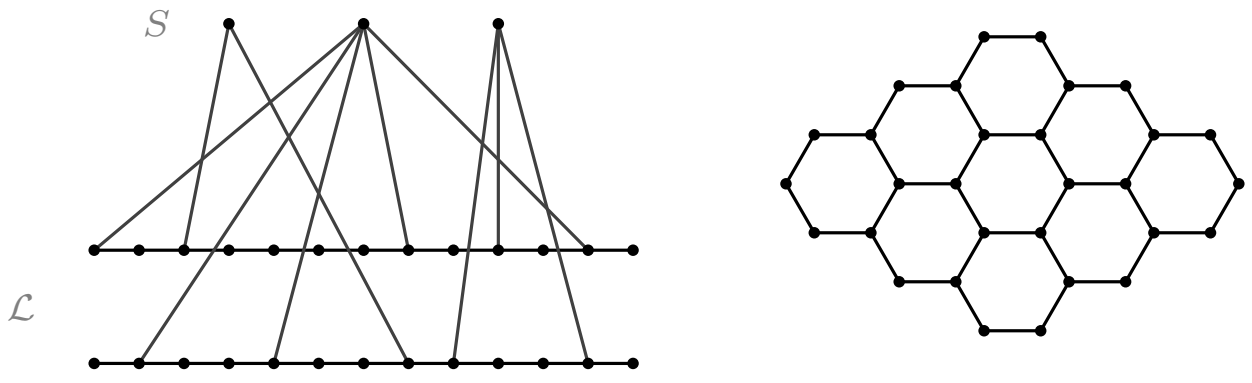
\begin{figure}[t]
\centering
\begin{tikzpicture}[manuscript graph, scale=0.9]
  % (a) Constellation
  \begin{scope}[yshift=.10cm,y=.80cm]
    \foreach \i in {1,2,3}
      \coordinate (s\i) at ({.99*\i},3.12);
    \foreach \i in {1,2}{
      \foreach \j in {0,...,12}
        \coordinate (l\i-\j) at ({.33*\j},{1.04*(2-\i)});
      \draw (l\i-0)--(l\i-12);
    }
    \foreach \i/\neighbors in {
      1/{1-2,2-7},
      2/{1-0,1-7,1-11,2-1,2-4},
      3/{1-9,2-8,2-11}}{
      \foreach \j in \neighbors
        \draw[black!75] (s\i)--(l\j);
    }
    \foreach \i in {1,2,3}
      \node[graph vertex] at (s\i) {};
    \foreach \i in {1,2}
      \foreach \j in {0,...,12}
        \node[graph vertex] at (l\i-\j) {};
    \node[left,text=gray,inner sep=3pt] at (.69,3.12) {$S$};
    \node[left,text=gray,inner sep=3pt] at (-.30,.52) {$\cL$};
    \coordinate (panel-a) at (1.98,0);
  \end{scope}

  % (b) Wall
  \begin{scope}[xshift=5.5cm,yshift=1.42cm,x=.26cm,y=.45cm,scale=.8]
    \foreach \i in {0,1,2}{
      \foreach \j in {0,1,2}{
        \pgfmathtruncatemacro{\cellx}{3*(\i+\j)}
        \pgfmathtruncatemacro{\celly}{\i-\j}
        \begin{scope}[shift={(\cellx,\celly)}]
          \draw (-2,0)--(-1,1)--(1,1)--(2,0);
          \ifnum\j=2\relax
            \draw (2,0)--(1,-1)--(-1,-1);
          \else
            \ifnum\i=0\relax
              \draw (1,-1)--(-1,-1);
            \fi
          \fi
          \ifnum\i=0\relax
            \draw (-1,-1)--(-2,0);
          \fi
        \end{scope}
      }
    }
    \foreach \y/\row in {
      -3/{5,7}, -2/{2,4,8,10}, -1/{-1,1,5,7,11,13},
       0/{-2,2,4,8,10,14}, 1/{-1,1,5,7,11,13},
       2/{2,4,8,10}, 3/{5,7}}{
      \foreach \x in \row
        \node[graph vertex] at (\x,\y) {};
    }
    \coordinate (panel-c) at (6,0);
  \end{scope}

\end{tikzpicture}
\caption{From left to right: $(3,2)$-constellation, the wall $W_{4\times 4}$.}
\label{fig:constellation}
\label{fig:wall}
\end{figure}

For $a,b\in\N$, an \emph{$(a,b)$-constellation} is a graph $H$
with a stable set $S$ of size $a$ such that $H\setminus S$ has
exactly $b$ components, each of which is a path containing a
neighbor of every vertex in $S$. Let $\cL$ be the family of
components of $H\setminus S$. We also denote $H$ by $(S,\cL)$.
An $(a,b)$-constellation in a graph $G$ is an induced subgraph
of $G$ that is an $(a,b)$-constellation. The sets $\{v\}$ for
$v\in S$ and $V(L)$ for $L\in\cL$ are the branch sets of an
induced $K_{a,b}$-model in $H$.
See Figure~\ref{fig:constellation}.

\section{The construction}\label{sec:construction}
In this section we present our construction.
Let $h\ge0$ be an integer and let $k=2^h$. We construct graphs $G_h$, each on $k$ disjoint induced cycles
$L_1,\ldots,L_k$, called \emph{layers}. Each layer consists of two ordered paths together with a vertex
adjacent to both left ends and a vertex adjacent to both right ends. The edges of these cycles are \emph{layer edges}, and two vertices joined by a layer edge are \emph{layer neighbors}. The edges between layers are \emph{spokes}.
For $v\in L_i$ let
$N^\uparrow_{G_h}(v)=N_{G_h}(v)\cap\bigcup_{j<i}V(L_j)$.
To construct $G_h$, we use the following rules R1, R2, R3.

\newcommand{\shadecopies}[1]{%
  \foreach \d in {0,...,4}
    \draw[graph band=graphgreen] ({6*\d},#1)--({6*\d+4},#1);}
\newcommand{\copynames}[1]{%
  \foreach \d in {0,...,4}
    \node[above,text=graphgreen,inner sep=5pt] at ({6*\d+2},#1) {$Q^\d$};
  \foreach \s in {1,...,4}
    \node[above,text=gray,inner sep=5pt] at ({6*\s-1},#1) {$a_\s$};}
\newcommand{\copyvertices}[1]{%
  \foreach \d in {0,...,4}
    \foreach \j in {0,...,4}
      \node[graph vertex] at ({6*\d+\j},#1) {};}
\tikzset{ordered copies/.style={x=.53cm,y=.80cm,scale=1.1}}

\begin{itemize}[leftmargin=2em,itemsep=.9ex]
\item[\textbf{R1}] \emph{Layers.}
The following paths are ordered from left to right. For $q\ge0$ let
\begin{align}\label{eq:path}
 Q(q)=\left\{\begin{array}{ll}
 u & \text{if }q=0,\\[2pt]
 Q^0a_1Q^1\cdots a_mQ^m & \text{if }q\ge1,\quad m=2^q.
 \end{array}\right.
\end{align}
Here $u$ is a single vertex. For $q\ge1$, the paths $Q^0,\ldots,Q^m$ are disjoint ordered
copies of $Q(q-1)$ and each $a_s$ is a new vertex joining the right end of $Q^{s-1}$
to the left end of $Q^s$.

Take $2k$ disjoint ordered copies $Q_i,Q'_i$ of $Q(h)$, $i\in[k]$. For each $i$,
join new \emph{folding vertices} $w_i^-,w_i^+$ to both left ends and both right ends,
respectively, to form $L_i$. Its \emph{unprimed path} $Q_i$ and \emph{primed path} $Q'_i$
are both ordered from the neighbor of $w_i^-$ to the neighbor of $w_i^+$ on that path.
If $h=0$ we stop here. For ordered paths $P=p_1\cdots p_n$ and $R=r_1\cdots r_n$,
let $\zeta_{P,R}$ be the unique order-preserving bijection
\[
 \zeta_{P,R}\colon V(P)\longrightarrow V(R),\qquad
 p_j\longmapsto r_j\quad (j\in[n]).
\]
For $1\le u\le v\le n$, we also write
$\zeta_{P,R}(p_u\cdots p_v)=r_u\cdots r_v$.
For $i,s\in[k]$ and $d\in\{0,\ldots,k\}$, let
\[
Q_i^d = \zeta_{Q(h),Q_i}(Q^d), \quad Q_i^{\prime d} = \zeta_{Q(h),Q'_i}(Q^d),
\]
\[
a_{s,i} = \zeta_{Q(h),Q_i}(a_s), \quad a'_{s,i} = \zeta_{Q(h),Q'_i}(a_s).
\]
For each $s\in[k]$, we call $\{a_{s,i}:i\in[k]\}$ the \emph{column at $a_s$}
and $\{a'_{s,i}:i\in[k]\}$ the \emph{primed column at $a_s$}.

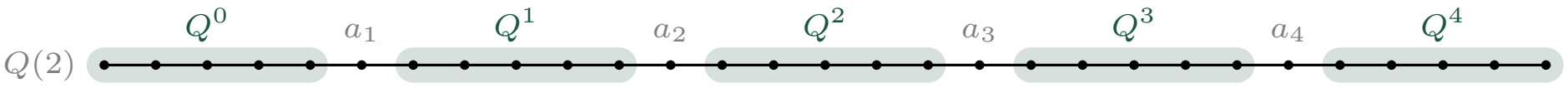
\begin{figure}[t]
\centering
\begin{tikzpicture}[manuscript graph,ordered copies, scale=0.7]
  \path[use as bounding box] (-2,-.22) rectangle (28.5,.4);
  \shadecopies{0}
  \draw (0,0)--(28,0);
  \copyvertices{0}
  \foreach \s in {1,...,4}
    \node[graph vertex] at ({6*\s-1},0) {};
  \node[left,graph label,inner sep=6pt] at (0,0) {$Q(2)$};
  \copynames{0}
\end{tikzpicture}
\caption{The five copies of $Q(1)$ in $Q(2)$.}\label{fig:two}
\end{figure}

\item[\textbf{R2}] \emph{Stars.}
For $r\in[k]$ and $v_i\in L_i$ $(i\in[k])$, the star on $v_1,\ldots,v_k$ with center $v_r$ has edge set $F_k$, where
\[
 F_i=\left\{\begin{array}{ll}
 \varnothing &\text{if }0\le i<r,\\
 \{v_jv_i:1\le j<i\} &\text{if }i=r,\\
 F_{i-1}\cup\{v_rv_i\} &\text{if }r<i\le k.
 \end{array}\right.
\]
We add stars in three places.
\begin{itemize}[leftmargin=1.5em,label=\textbullet]
\item On the left folding vertices $W^-=\{w_i^-:i\in[k]\}$, with center $w_1^-$.
\item On the right folding vertices $W^+=\{w_i^+:i\in[k]\}$, with center $w_k^+$.
\item In the column at $a_s$, $s\in[k]$, join the center $a_{s,s}$ to $a_{s,i}$ for every
$i\in[k]\setminus\{s\}$. We do the same on the primed paths, with center $a'_{s,s}$.
\end{itemize}

\item[\textbf{R3}] \emph{Copying and removing spokes.}
Fix $d\in\{0,\ldots,k\}$ and $b\in\{0,k/2\}$. In this rule, $Q_r,Q'_r$
denote the two ordered paths of $L_r$ in $G_{h-1}$, and
$Q_{b+r}^d,Q_{b+r}^{\prime d}$ denote the subpaths of $L_{b+r}$ in $G_h$
defined in R1. Define the bijection $\varphi=\varphi_{b,d}$ by
\begin{align*}
 \varphi_{b,d}\colon
 \bigcup_{r=1}^{k/2}\bigl(V(Q_r)\cup V(Q'_r)\bigr)
 &\longrightarrow
 \bigcup_{r=1}^{k/2}\bigl(V(Q_{b+r}^d)\cup V(Q_{b+r}^{\prime d})\bigr),\\
 \varphi_{b,d}(x)
 &=
 \begin{cases}
  \zeta_{Q_r,Q_{b+r}^d}(x)
     & \text{if }x\in V(Q_r),\quad r\in[k/2],\\[2pt]
  \zeta_{Q'_r,Q_{b+r}^{\prime d}}(x)
     & \text{if }x\in V(Q'_r),\quad r\in[k/2].
 \end{cases}
\end{align*}
For $x\in V(Q_r)\cup V(Q'_r)$ let $i=b+r$. No spoke at $x$ ends at a folding vertex,
so $\varphi$ is defined on $N^\uparrow_{G_{h-1}}(x)$. We define
\[
 N^\uparrow_{G_h}(\varphi(x))=\left\{\begin{array}{ll}
 \varphi(N^\uparrow_{G_{h-1}}(x)) & \text{if }i\le d,\\[2pt]
 \varphi(N^\uparrow_{G_{h-1}}(x))\setminus\bigcup_{t=1}^d V(L_t)
     &\text{if }d<i.
 \end{array}\right.
\]
Thus R3 applies separately to the two halves of the layers. For $b<i<j\le b+k/2$,
consider a spoke of $G_{h-1}$ between $L_{i-b}$ and $L_{j-b}$ outside the two folding
stars. We copy it between $L_i$ and $L_j$ in two places.
\begin{itemize}[leftmargin=1.5em,label=\textbullet]
\item \emph{Before $a_i$}, in $Q^0,\ldots,Q^{i-1}$.
\item \emph{After $a_j$}, in $Q^j,\ldots,Q^k$.
\end{itemize}
No such spoke is copied between $a_i$ and $a_j$. The same rule applies to the primed paths.
\end{itemize}
For $h\ge1$, let $E_2$ and $E_3$ be the sets of spokes obtained by applying R2 and R3, respectively. We define
\[
 G_h=\left\{\begin{array}{ll}
 L_1 & \text{if }h=0,\\[3pt]
 \displaystyle\left(\bigcup_{i=1}^{k}V(L_i),\
 \left(\bigcup_{i=1}^{k}E(L_i)\right)\cup E_2\cup E_3\right)&\text{if }h\ge1.
 \end{array}\right.
\]

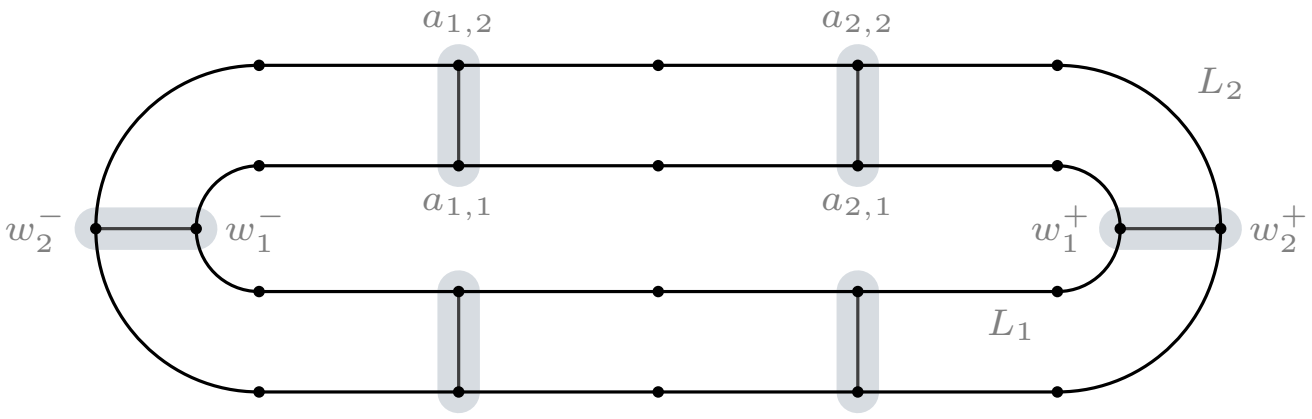
\begin{figure}[t]
\centering
\begin{tikzpicture}[manuscript graph,scale=.8]
  \foreach \sign in {-1,1}{
    \foreach \x in {-1.65,1.65}
      \draw[graph band=graphblue] (\x,.52*\sign)--(\x,1.35*\sign);
    \draw[graph band=graphblue] (3.82*\sign,0)--(4.65*\sign,0);
  }
  \foreach \r in {.52,1.35}{
    \draw (-3.3,\r)--(3.3,\r)
      arc[start angle=90,end angle=-90,radius=\r cm]--(-3.3,-\r)
      arc[start angle=-90,end angle=-270,radius=\r cm];
  }
  \foreach \sign in {-1,1}{
    \foreach \x in {-1.65,1.65}
      \draw[graph spoke] (\x,.52*\sign)--(\x,1.35*\sign);
    \draw[graph spoke] (3.82*\sign,0)--(4.65*\sign,0);
    \foreach \r in {.52,1.35}{
      \foreach \x in {-3.3,-1.65,0,1.65,3.3}
        \node[graph vertex] at (\x,\r*\sign) {};
      \node[graph vertex] at ({(3.3+\r)*\sign},0) {};
    }
  }
  \foreach \x/\s in {-1.65/1,1.65/2}{
    \node[above,graph label,inner sep=5pt] at (\x,1.35) {$a_{\s,2}$};
    \node[below,graph label,inner sep=5pt] at (\x,.52) {$a_{\s,1}$};
  }
  \node[left,graph label,inner sep=5pt] at (-4.65,0) {$w_2^-$};
  \node[right,graph label,inner sep=5pt] at (-3.82,0) {$w_1^-$};
  \node[left,graph label,inner sep=5pt] at (3.82,0) {$w_1^+$};
  \node[right,graph label,inner sep=5pt] at (4.65,0) {$w_2^+$};
  \node[above right,graph label] at (4.30,.93) {$L_2$};
  \node[below,graph label] at (2.92,-.52) {$L_1$};
\end{tikzpicture}
\caption{The graph $G_1$ and its six spokes (in blue).}\label{fig:one}
\end{figure}

\begin{figure}[t]
\centering
\begin{tikzpicture}[manuscript graph,ordered copies, scale=0.7]
  \path[use as bounding box] (-2,-.22) rectangle (28.5,3.4);

  \foreach \s in {1,...,4}{
    \foreach \j in {1,...,4}{
      \ifnum\j=\s\relax
        \coordinate (v\s-\j) at ({6*\s-1.5},\j-1);
      \else
        \coordinate (v\s-\j) at ({6*\s-.78},\j-1);
      \fi
    }
  }
  \foreach \i in {0,...,3}{\shadecopies{\i}}
  \begin{scope}[transparency group,opacity=.18]
    \foreach \s in {1,...,4}{
      \foreach \j in {1,...,4}{
        \ifnum\j=\s\relax\else
          \draw[graphblue,line width=4.6pt] (v\s-\s)--(v\s-\j);
        \fi
      }
    }
  \end{scope}
  \foreach \i in {1,...,4}{
    \draw (0,\i-1)--(28,\i-1);
    \node[left,graph label,inner sep=6pt] at (0,\i-1) {$Q_\i$};
  }
  \foreach \s in {1,...,4}{
    \foreach \j in {1,...,4}{
      \ifnum\j=\s\relax\else
        \draw[graph spoke] (v\s-\s)--(v\s-\j);
      \fi
    }
  }
  \foreach \d in {0,...,4}{
    \foreach \i in {1,3}{
      \foreach \p in {1,3}{
        \ifnum\d=\i\relax
          \draw[black!35,dash pattern=on 1.6pt off 1.8pt] ({6*\d+\p},\i-1)--++(0,1);
        \else
          \draw[graph spoke] ({6*\d+\p},\i-1)--++(0,1);
        \fi
      }
    }
  }
  \foreach \i in {0,...,3}{\copyvertices{\i}}
  \foreach \s in {1,...,4}
    \foreach \i in {1,...,4}
      \node[graph vertex] at (v\s-\i) {};
  \copynames{3}
\end{tikzpicture}
\caption{The four unprimed paths in $G_2$. The dashed segments indicate omitted spokes.}\label{fig:omission}
\end{figure}
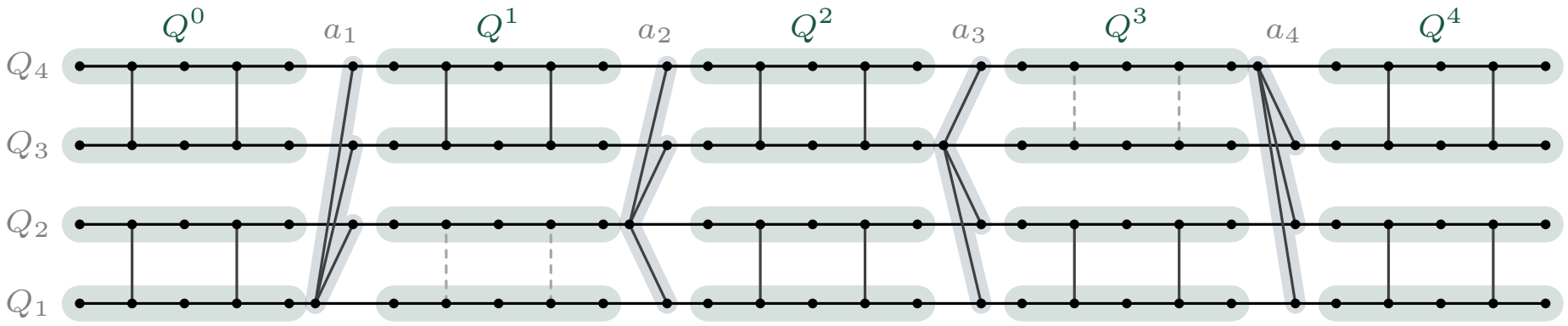

For $h=1$, R2 gives all six spokes (see Figure~\ref{fig:one}).
In $G_2$, R3 omits both spokes between $Q_1^1,Q_2^1$ and both between $Q_3^3,Q_4^3$ (see Figure~\ref{fig:omission}).

Figure~\ref{fig:overview} shows all stars of R2 and all spokes of R3 at $d=0$ and $d=8$.

\newcommand{\eightlayers}[3]{%
  \def\halfspan{#1}
  \foreach \i in {1,...,8}{
    \pgfmathsetmacro{\rx}{8.5+28*(\i-1)/7}
    \pgfmathsetmacro{\ry}{\heightoflayer{\i}-7.5}
    \coordinate (left\i) at ({-\halfspan-\rx},{\i==1 ? -7.5 : 7.5});
    \coordinate (right\i) at ({\halfspan+\rx},{\i==8 ? -7.5 : 7.5});
    \draw[#3] (left\i)--({-\halfspan-\rx},-7.5)
      arc[start angle=180,end angle=270,x radius=\rx bp,y radius=\ry bp]
      --(\halfspan,{-7.5-\ry})
      arc[start angle=270,end angle=360,x radius=\rx bp,y radius=\ry bp]
      --(right\i);
    \draw[#2] (left\i)--({-\halfspan-\rx},7.5)
      arc[start angle=180,end angle=90,x radius=\rx bp,y radius=\ry bp]
      --(\halfspan,{7.5+\ry})
      arc[start angle=90,end angle=0,x radius=\rx bp,y radius=\ry bp]
      --(right\i);
  }
  \foreach \i in {1,...,7}{
    \pgfmathtruncatemacro{\j}{\i+1}
    \draw[folding spoke] (left1)--(left\j) (right8)--(right\i);
  }
  \foreach \i in {1,...,8}{
    \node[graph vertex,fill=#2] at (left\i) {};
    \node[graph vertex,fill=#2] at (right\i) {};
  }
  \node[right,graph label] at (left1) {$w_1^-$};
  \node[right,graph label] at (right8) {$w_8^+$};
  \node[below,graph label] at ({\halfspan-3},{\heightoflayer{1}}) {$L_1$};
  \node[above right,graph label] at ({\halfspan+16},{\heightoflayer{8}-5}) {$L_8$};}
\newcommand{\columnstar}[3]{%
  \coordinate (center#1) at (#2,{\heightoflayer{#1}});
  \foreach \j in {1,...,8}{
    \ifnum\j=#1\relax\else
      \coordinate (leaf#1-\j) at (#3,{\heightoflayer{\j}});
      \draw[column spoke] (center#1)--(leaf#1-\j);
      \node[graph vertex,fill=columnink] at (leaf#1-\j) {};
    \fi
  }
  \node[graph vertex,fill=columnink] at (center#1) {};}
\newcommand{\fourcopies}[4]{%
  \foreach \d in {0,...,4}{
    \foreach \i in {1,3}{
      \ifnum\d=\i\relax\else
        \foreach \p in {1,3}{
          \draw[small spoke] ({#2*\d+#1*\p},\i-1)--++(0,1);
          \ifcompactview
            \foreach \u in {0,1}
              \node[graph vertex,fill=copyink] at ({#2*\d+#1*\p},\i-1+\u) {};
          \fi
        }
      \fi
    }
    \ifcompactview\else
      \foreach \i in {0,...,3}
        \foreach \p in {0,...,4}
          \node[graph vertex,fill=copyink] at ({#2*\d+#1*\p},\i) {};
    \fi
  }
  \foreach \s in {1,...,4}{
    \pgfmathsetmacro{\ax}{#2*(\s-.5)+2*#1}
    \coordinate (apex) at ({\ax-#3/2},\s-1);
    \foreach \j in {1,...,4}{
      \ifnum\s=\j\relax\else
        \pgfmathtruncatemacro{\ok}{(\j<=#4)==(\s<=#4)}
        \ifnum\ok=1\relax
          \draw[small spoke] (apex)--({\ax+#3/2},\j-1);
        \fi
        \ifcompactview
          \ifnum\ok=1\relax
            \node[graph vertex,fill=copyink] at ({\ax+#3/2},\j-1) {};
          \fi
        \else
          \node[graph vertex,fill=copyink] at ({\ax+#3/2},\j-1) {};
        \fi
      \fi
    }
    \node[graph vertex,fill=copyink] at (apex) {};
  }}
\newif\ifcompactview
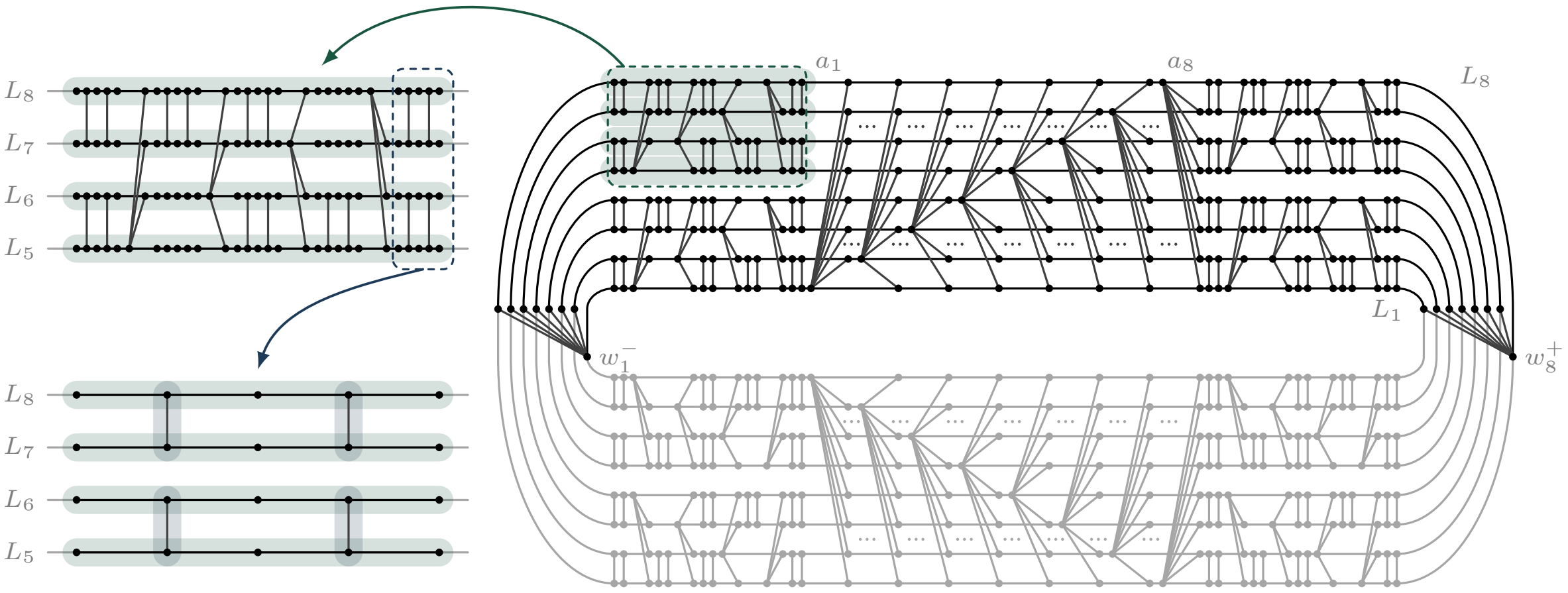
\begin{figure}[t]
\centering
\begin{tikzpicture}[manuscript graph,x=1bp,y=1bp,folding spoke/.style={graph spoke}, scale=0.9]
  \def\heightoflayer#1{14+9.25*(#1-1)}
  \foreach \i in {5,...,8}
    \draw[graph band=graphgreen] (-123,{\heightoflayer{\i}})--(-64,{\heightoflayer{\i}});
  \eightlayers{123}{black}{black!35}
  \compactviewtrue
  \foreach \sign/\ink/\edge in {1/black/black!75,-1/black!35/black!35}{
    \begin{scope}[yscale=\sign,column spoke/.style={draw=\edge},
                 small spoke/.style={draw=\edge}]
      \colorlet{columnink}{\ink}
      \colorlet{copyink}{\ink}
      \foreach \s in {1,...,8}{
        \pgfmathsetmacro{\xstar}{15.8*(\s-4.5)}
        \columnstar{\s}{{\xstar-5.85}}{{\xstar+5.85}}
      }
      \foreach \y in {14,51}{
        \foreach \start in {-124.5,62.5}{
          \begin{scope}[shift={(\start,\y)},y=9.25bp]
            \fourcopies{1.5}{14}{5}{0}
          \end{scope}
        }
      }
      \foreach \bottom/\top in {-48.4/-43.5,-33.1/-28.1,-15.8/-12.9,
                                2.2/2.0,18.9/15.8,35.3/29.2,51.4/45.7}{
        \foreach \z/\y in {\bottom/27.875,\top/64.875}
          \foreach \off in {-2.15,0,2.15}
            \fill[\edge] ({\z+\off},\y) circle[radius=.46bp];
      }
    \end{scope}
  }
  \node[above,graph label] at (-55.3,78.75) {$a_1$};
  \node[above,graph label] at (55.3,78.75) {$a_8$};
  \draw[graph guide=graphgreen] (-125,46) rectangle (-62.6,83.75);
  \draw[graphgreen,line width=.7pt,-latex] (-120,83.75)
    .. controls (-141,108) and (-191,108) .. (-215,84);
  \compactviewfalse
  \begin{scope}[shift={(-292,26.5)},y=16.5bp,small spoke/.style={graph spoke}]
    \colorlet{copyink}{black}
    \foreach \i in {0,...,3}{
      \pgfmathtruncatemacro{\index}{\i+5}
      \draw[black!35] (-9,\i)--(123,\i);
      \draw[graph band=graphgreen] (0,\i)--(114,\i);
      \draw (0,\i)--(114,\i);
      \node[left,graph label] at (-9,\i) {$L_{\index}$};
    }
    \fourcopies{3.2}{25.3}{5}{0}
  \end{scope}
  \draw[graph guide=graphblue] (-192.6,20) rectangle (-173.6,83);
  \draw[graphblue,line width=.7pt,-latex] (-183.1,20)
    .. controls (-204,15) and (-228,9) .. (-235,-11.5);
  \begin{scope}[shift={(-292,-69)},x=28.5bp,y=16.5bp]
    \foreach \i in {0,...,3}{
      \pgfmathtruncatemacro{\index}{\i+5}
      \draw[black!35] (-.316,\i)--(4.316,\i);
      \draw[graph band=graphgreen] (0,\i)--(4,\i);
      \node[left,graph label] at (-.316,\i) {$L_{\index}$};
    }
    \foreach \p in {1,3}{
      \foreach \i in {0,2}{
        \draw[graph band=graphblue] (\p,\i)--++(0,1);
        \draw[graph spoke] (\p,\i)--++(0,1);
      }
    }
    \foreach \i in {0,...,3}{
      \draw (0,\i)--(4,\i);
      \foreach \p in {0,...,4}
        \node[graph vertex] at (\p,\i) {};
    }
  \end{scope}
\end{tikzpicture}
\caption{The graph $G_3$.}\label{fig:overview}
\end{figure}
\section{Excluding Walls and Bicliques}\label{sec:wall-bicliques}
The goal of this section is two prove the two ingredients we need to prove our~\cref{thm:main}, namely, we will show that, for all $h\geq 0$, graphs generated by $G_h$ have no $W_{t,t}$ or $K_{t,t}$ as an induced minor.

\subsection{Excluding a wall}
We show that contracting the spokes of any induced subgraph of $G_h$ yields a series-parallel graph. Before we proceed, we first need a few definitions and notation.

Fix $h\ge 0$, let $G=G_h$ and let $k=2^h$. For $i\in[k]$ and $v\in V(L_i)$, define
\begin{align*}
 \pi\colon V(G)&\longrightarrow V(L_1),\\
 \pi(v)&=
 \begin{cases}
  w_1^- &\text{if }v=w_i^-,\\
  w_1^+ &\text{if }v=w_i^+,\\
  \zeta_{Q_i,Q_1}(v) &\text{if }v\in V(Q_i),\\
  \zeta_{Q'_i,Q'_1}(v) &\text{if }v\in V(Q'_i).
 \end{cases}
\end{align*}
By R1, $\pi|_{V(L_i)}$ is an isomorphism from $L_i$ to $L_1$ for every $i\in[k]$.
By R2 and R3, $\pi(x)=\pi(y)$ for every spoke $xy$. In particular, if
$X\subseteq V(G)$ is connected in $G$, then $\pi(X)=\{\pi(v):v\in X\}$ is connected in $L_1$.

For $0\le s\le h$, let $\mathcal D_s$ be the family of copies of $Q(s)$ in
$Q(h)$ arising in R1. More precisely, let $\mathcal D_h=\{Q(h)\}$. For
$s=h,h-1,\ldots,1$, write each $D\in\mathcal D_s$ as
\[
 D=D^0a_1(D)D^1\cdots a_{2^s}(D)D^{2^s},
 \qquad\text{and let}\qquad
 \mathcal D_{s-1}=\{D^d:D\in\mathcal D_s,\ 0\le d\le 2^s\},
\]
where $D^0,\ldots,D^{2^s}$ are the consecutive copies of $Q(s-1)$ obtained by R1.
For $s\in[h]$,
$D\in\mathcal D_s$, $i\in[k]$ and $j\in[2^s]$, write
\[
 a_{j,i}(D)=\zeta_{Q(h),Q_i}(a_j(D)),\qquad
 a'_{j,i}(D)=\zeta_{Q(h),Q'_i}(a_j(D)).
\]

The \emph{level} of a vertex $v$ is denoted by $\lambda(v)$.
We define $\lambda\colon V(G)\to\{0,\ldots,h+1\}$ as follows.
For $i\in[k]$ and $v\in V(L_i)$, let
\[
 \lambda(v)=
 \begin{cases}
 0 &\text{if }v\text{ belongs to a recursive copy of }Q(0)\text{ in }Q_i\text{ or }Q'_i,\\
 s &\text{if }v\in\{a_{j,i}(D),a'_{j,i}(D)\}
       \text{ for some }D\in\mathcal D_s,\ j\in[2^s]\quad(s\in[h]),\\
 h+1 &\text{if }v\in\{w_i^-,w_i^+\}.
 \end{cases}
\]
These cases are disjoint and exhaustive by R1, and $\lambda(v)=\lambda(\pi(v))$.

For $s\in[h]$, partition $[k]$ into consecutive intervals of size $2^s$.
By an interval of size $2^s$ we always mean a member of this partition.
For $i\in[k]$, let $i_s=1+((i-1)\bmod 2^s)$ be the position of $i$ in its interval.
For $D\in\mathcal D_s$, let
\[
 Z(D)=\bigcup_{i\in[k]}\{a_{i_s,i}(D),a'_{i_s,i}(D)\},
 \qquad
 Z=\{w_1^-,w_k^+\}\cup\bigcup_{s=1}^h\ \bigcup_{D\in\mathcal D_s}Z(D).
\]
We call the vertices of $Z$ \emph{centers}. Since $Z(D)$ meets each of $Q_i,Q'_i$
in one vertex, $L_i\setminus Z(D)$ has two components $C_i^-(D),C_i^+(D)$
containing $w_i^-,w_i^+$, respectively. Define the two \emph{sides} of $Z(D)$ by
\[
 U^-(D)=\bigcup_{i\in[k]}V(C_i^-(D)),\qquad
 U^+(D)=\bigcup_{i\in[k]}V(C_i^+(D)).
\]

By R2 and R3 the spokes form a star forest. Indeed, the stars of R2 are
vertex-disjoint, and the copies in R3 are pairwise disjoint and avoid these stars.
Each nontrivial component of this forest contains exactly one vertex of $Z$,
adjacent to all its other vertices. We call the common level of the ends of a
spoke its \emph{level}. A spoke of level $s\in[h]$ joins layers whose indices
belong to the same interval of size $2^s$, since every offset in R3 at a later
step is divisible by $2^s$.

For $s\in[h]$ and $D\in\mathcal D_s$, we have
\begin{equation}\label{eq:separation}
 U^-(D)\text{ and }U^+(D)\text{ are anticomplete in }G.
\end{equation}
Indeed, no layer edge joins the two sides. Let $xy$ be a spoke disjoint
from $Z(D)$, with $x\in L_i$ and $y\in L_j$. Outside the images of $D$,
corresponding vertices are on the same side. Within these images every spoke
of level $s$ meets $Z(D)$. Thus we need only consider the case where $x,y$
lie in corresponding images of $D^d$. By R1, $x\in U^-(D)$ if and only if
$d<i_s$, and similarly for $y$. By R3, either $d<\min\{i_s,j_s\}$ or
$d\ge\max\{i_s,j_s\}$. This proves~\eqref{eq:separation}.

Recall that a graph is \emph{series-parallel} if it has no $K_4$ minor, or equivalently, if it has treewidth at most two.

For an induced subgraph $H$ of $G$, let $H^{\blackcircle}$ be the graph obtained
from $H$ by contracting all its spokes. We identify the vertex of $H^{\blackcircle}$
corresponding to a (nontrivial) star with its center. Vertices incident with
no spoke of $H$ are unchanged. Let $\rho\colon V(H)\to V(H^{\blackcircle})$ be the
contraction map. Thus $V(H^{\blackcircle})\subseteq V(H)$, $\rho$ fixes every vertex of
$Z\cap V(H)$, and
\[
 \rho^{-1}(z)=N_H[z]\cap\pi^{-1}(\pi(z))\qquad (z\in V(H^{\blackcircle})).
\]
Each edge of $H^{\blackcircle}$ comes from a layer edge and hence projects under $\pi$
to an edge of $L_1$. Also each set $\rho^{-1}(z)$ is connected.
Thus, if $X$ is connected in $H^{\blackcircle}$, then $\pi(X)$ is connected in $L_1$
and $\rho^{-1}(X)$ is connected in $H$.

We prove the following:

\begin{figure}[t]
\centering
\begin{tikzpicture}[manuscript graph,x=.88cm,y=.82cm,
  hub/.style={graph vertex,minimum size=2.85pt,fill=graphblue},
  inner hub/.style={graph vertex,minimum size=2.85pt,fill=graphgreen}, scale=0.8]
  
  \foreach \s in {-1,1}{
    \begin{scope}[xscale=\s,yscale=\s]
      \def\outerstar{(3.72,.5)--(3,1.5)
                     (3.72,.5)--(3,-.5)
                     (3.72,.5)--(3,-1.5)}
      \draw[graph band=graphblue] \outerstar;
      \draw[graphblue] \outerstar;
      \foreach \x in {-1,1}{
        \draw[graph band=graphgreen] (\x,.5)--(\x,1.5);
        \draw[graphgreen] (\x,.5)--(\x,1.5);
      }
    \end{scope}
  }
  \foreach \i/\y/\a/\b in {1/-1.5/-3/3,2/-.5/-3.72/3,
                            3/.5/-3/3.72,4/1.5/-3/3}{
    \draw (\a,\y)--(\b,\y);
    \foreach \x in {\a,-2,-1,0,1,2,\b}
      \node[graph vertex] at (\x,\y) {};
    \node[above,graph label] at (0,\y) {$Q_\i^2$};
  }
  \foreach \s in {-1,1}{
    \node[hub] at (3.72*\s,.5*\s) {};
    \node[inner hub] at (\s,1.5*\s) {};
    \node[inner hub] at (-\s,.5*\s) {};
  }
  \node[left,text=graphblue,inner sep=4pt] at (-3.72,-.5) {$a_{2,2}$};
  \node[right,text=graphblue,inner sep=4pt] at (3.72,.5) {$a_{3,3}$};
  \node[below,inner sep=6pt] at (0,-1.65) {$H$};

  \draw[-latex,line width=.7pt] (4.51,0)--(5.71,0)
    node[midway,above,inner sep=3pt] {$\rho$};

  \begin{scope}[shift={(9.44,0)}]
    \foreach \s in {-1,1}{
      \begin{scope}[yscale=\s]
        \foreach \t in {-1,1}{
          \begin{scope}[xscale=\t]
            \draw (3,0) .. controls (2.86,1.77) and (1.85,1.95) .. (1,1)
              node[pos=.57,graph vertex] {};
            \draw (3,0) .. controls (2.42,.70) and (1.65,.27) .. (1,1)
              node[midway,graph vertex] {};
          \end{scope}
          \draw (-1,1) .. controls (-.5,{1+.67*\t}) and (.5,{1+.67*\t}) .. (1,1)
            node[midway,graph vertex] {};
        }
      \end{scope}
    }
    \foreach \s in {-1,1}{
      \foreach \t in {-1,1}{
        \fill[graphgreen,opacity=.18] (\t,\s) circle[radius=4pt];
        \node[inner hub] at (\t,\s) {};
      }
      \fill[graphblue,opacity=.18] (3*\s,0) circle[radius=4pt];
      \node[hub] at (3*\s,0) {};
    }
    \node[right,text=graphblue,inner sep=9pt] at (-3,0) {$a_{2,2}$};
    \node[left,text=graphblue,inner sep=9pt] at (3,0) {$a_{3,3}$};
    \node[below,inner sep=6pt] at (0,-1.65) {$H^{\blackcircle}$};
  \end{scope}
\end{tikzpicture}
\caption{Contracting the shaded spokes of
$H=G_2\bigl[\bigcup_{i=1}^4 V(a_{2,i}Q_i^2a_{3,i})\bigr]$ gives $H^{\blackcircle}$.}
\label{fig:spoke-contraction}
\end{figure}
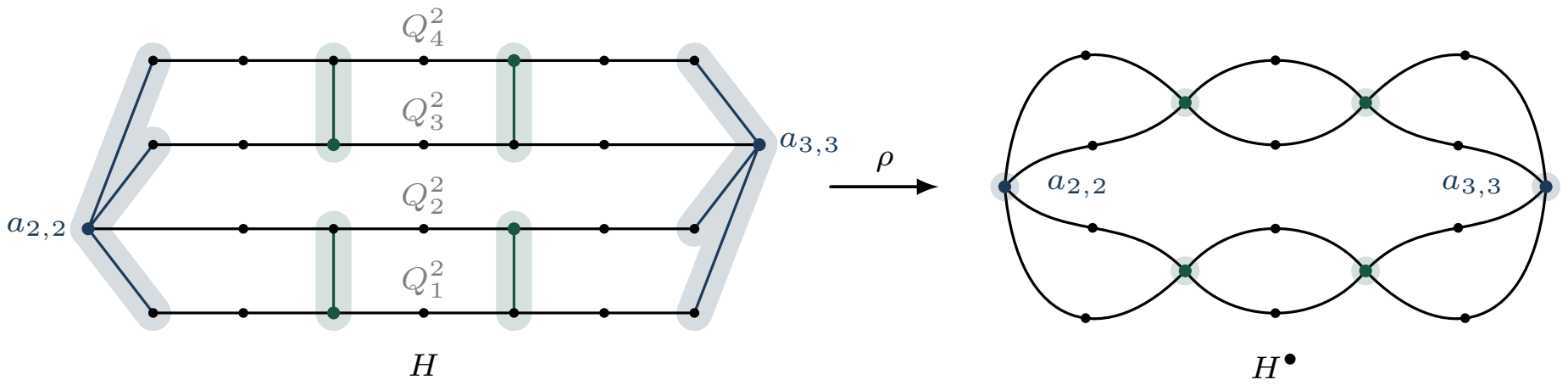

\begin{lemma}\label{lem:sp}
For every $h\ge0$ and every induced subgraph $H$ of $G_h$, the induced
minor $H^{\blackcircle}$ obtained from $H$ by contracting all its spokes is series-parallel.
\end{lemma}
\begin{proof}
We use the following consequence of R3.

\begin{claim}\label{cl:return}
Let $x\in Z\cap V(L_i)$ and $y\in V(L_j)\setminus N_G[x]$ with
$\pi(x)=\pi(y)$, and let $s=\lambda(x)$. Then $s\le h$ and every $x$-$y$ path in $G$
has an internal vertex in $Z$ of level greater than $s$.
\end{claim}
\begin{claimproof}
Since $\pi$ is injective on each layer, $i\ne j$. By R2, $x$ is not a folding
vertex, so $s\le h$.
If $i,j$ belong to different intervals of size $2^s$, every $x$-$y$ path
uses a spoke joining two such intervals. As the partitions are nested,
this spoke has level greater than $s$ and one of its ends belongs to $Z$.

Now suppose that $i,j$ belong to the same interval of size $2^s$. Then R2 in $G_s$ gives the spoke corresponding to $xy$, since
$x$ is a center and $\pi(x)=\pi(y)$. As $xy\notin E(G)$, R3 omits it
at some step $q>s$. Thus $x,y$ lie in corresponding images of $D^d$ for
some $D\in\mathcal D_q$ with $\min\{i_q,j_q\}\le d<\max\{i_q,j_q\}$.
Hence $x,y$ lie on opposite sides of $Z(D)$. By~\eqref{eq:separation},
every $x$-$y$ path meets $Z(D)$, whose vertices have level $q>s$.
\end{claimproof}

Suppose that $H^{\blackcircle}$ has a $K_4$ minor. Since $K_4$ is subcubic, $H^{\blackcircle}$ contains
a subdivision of $K_4$. Each of its four branch vertices belongs to $Z$,
since every vertex of $H^{\blackcircle}$ outside $Z$ has at most two neighbors in $H^{\blackcircle}$.
Choose a branch vertex $a$ of minimum level among the four, and let $s=\lambda(a)$.
Follow the three subdivided edges from $a$, stopping on each at the first
center after $a$ of level at least $s$. Such a center exists since the other end
is a branch vertex. Let $X_1,X_2,X_3$ be the resulting paths and let $b_i$ be the end
of $X_i$ distinct from $a$. Let
\[
 S=\bigcup_{i=1}^{3}\bigl(V(X_i)\setminus\{b_i\}\bigr).
\]
Then $S$ is connected, $b_1,b_2,b_3$ are distinct vertices of $N_{H^{\blackcircle}}(S)$,
and every center in $S$ has level at most $s$.

We claim that $\pi(b_1),\pi(b_2),\pi(b_3)$ are distinct and lie outside
$\pi(S)$. Otherwise $\pi(b_i)=\pi(y)$ for some $i\in[3]$ and some
$y\in S\cup\{b_1,b_2,b_3\}$ distinct from $b_i$. Since $H$ is induced, an edge $b_i y$ of $G$
would be a spoke of $H$, contrary to $\rho(b_i)=b_i\ne y=\rho(y)$.
But $S\cup\{b_i,y\}$ is connected in $H^{\blackcircle}$, so $\rho^{-1}(S\cup\{b_i,y\})$
is connected in $H$. Every center in this preimage has level at most
$\lambda(b_i)$, since $\rho$ fixes all centers of $H$ and
$\lambda(y)=\lambda(b_i)\ge s$. This contradicts~\cref{cl:return}.

Consequently $\pi(b_1),\pi(b_2),\pi(b_3)$ are distinct neighbors of $\pi(S)$ in
$L_1$, which is impossible since $\pi(S)$ is connected in a cycle. This proves~\cref{lem:sp}.
\end{proof}

\begin{lemma}\label{lem:wall}
There exists $c_{\ref{lem:wall}}\in\mathbb N$ such that for all
$h\ge 0$ and $t\ge c_{\ref{lem:wall}}$, $G_h$ has no $W_{t,t}$ as an induced minor.
\end{lemma}

\begin{proof}
It is enough to show that for every $h\ge 0$ and every nonempty induced minor $J$ of $G_h$,
$\tw(J)\le 3\Delta(J)+2.$
Indeed, since $\tw(W_{t,t})=t$ and $\Delta(W_{t,t})\le3$, we may then take
$c_{\ref{lem:wall}}=12$.
Let $(B_v:v\in V(J))$ be an induced minor model of $J$ in $G=G_h$,
and let $H=G[\bigcup_{v\in V(J)}B_v]$. Let $\rho\colon V(H)\to V(H^{\blackcircle})$
be the contraction map. By~\cref{lem:sp}, $H^{\blackcircle}$ has a tree decomposition
$(T,\beta)$ of width at most two. For $u\in V(T)$, let
\[
 \beta'(u)=\{v\in V(J):\rho(B_v)\cap\beta(u)\ne\varnothing\}.
\]
For $v\in V(J)$, $\rho(B_v)$ is nonempty and connected in $H^{\blackcircle}$.
Thus the nodes $u$ with $v\in\beta'(u)$ induce a nonempty subtree of $T$,
since they form the union of the subtrees for the vertices of $\rho(B_v)$
and the subtrees of adjacent vertices intersect.
For $vw\in E(J)$, an edge between $B_v$ and $B_w$ maps under $\rho$ to
a vertex or an edge of $H^{\blackcircle}$. In either case some bag of $(T,\beta)$ meets
both $\rho(B_v)$ and $\rho(B_w)$. Hence $(T,\beta')$ is a tree decomposition of $J$.

Fix $u\in V(T)$. For $z\in\beta(u)$, let $v$ be the unique vertex of $J$ with $z\in B_v$.
Since $\rho^{-1}(z)\subseteq N_H[z]$ and the model is induced, we have
$
 \{w\in V(J):z\in\rho(B_w)\}\subseteq N_J[v].
$
Thus $\beta'(u)$ is covered by at most three closed neighborhoods in $J$.
Consequently
\[
 \tw(J)\le \max_{u\in V(T)}|\beta'(u)|-1
 \le 3(\Delta(J)+1)-1=3\Delta(J)+2.
\]
This completes the proof of~\cref{lem:wall}.
\end{proof}

\subsection{Excluding a biclique}
Recall that an \emph{$(s,\ell)$-constellation} $(S,\mathcal L)$ in $G$ consists of
a stable set $S$ of size $s$ and a family $\mathcal L$ of $\ell$ pairwise
anticomplete induced paths in $G\setminus S$, each containing a neighbor of
every vertex of $S$.
We use the following result of~\cite{chs}.

\begin{lemma}[Chudnovsky, Hajebi and Spirkl~\cite{chs}]\label{lem:constellation}
For all $\ell,r,s\in\mathbb N$ there exists $c_{\ref{lem:constellation}}=c_{\ref{lem:constellation}}(\ell,r,s)\in\mathbb N$
with the following property. If a graph $G$ has $K_{c_{\ref{lem:constellation}},c_{\ref{lem:constellation}}}$
as an induced minor, then one of the following holds.
\begin{enumerate}[label=\textup{(\arabic*)}]
\item There is an induced minor of $G$ isomorphic to $W_{r\times r}$.
\item There is an $(s,\ell)$-constellation in $G$.
\end{enumerate}
\end{lemma}

We can now prove the following:

\begin{lemma}\label{lem:biclique}
There is a constant $c_{\ref{lem:biclique}}\in\mathbb N$ such that for all $h,t\in\mathbb N$
with $t\ge c_{\ref{lem:biclique}}$, $G_h$ has no induced minor isomorphic to $K_{t,t}$.
\end{lemma}

\begin{proof}
Let $r=c_{\ref{lem:wall}}$ and let $c_{\ref{lem:biclique}}=c_{\ref{lem:constellation}}(7,r,2)$.
By~\cref{lem:wall,lem:constellation}, it suffices to show that for every
$h\ge0$, there is no $(2,7)$-constellation in $G_h$. Indeed, if
$t\ge c_{\ref{lem:biclique}}$, then an induced minor model of $K_{t,t}$
can be restricted to $c_{\ref{lem:biclique}}$ branch sets on each side.

We first prove the following.

\begin{claim}\label{cl:three-projections}
Let $1\le s\le h$, let $D\in\mathcal D_s$ and let $R$ be the image of $D$
in $Q_1$ or $Q'_1$. Let $C$ be a connected set in $G_h$ such that
$\lambda(v)\le s+1$ for every $v\in C$. Let $\mathcal A$ be a family
of pairwise anticomplete connected subsets of $C$ such that
$\pi(A)=V(R)$ for every $A\in\mathcal A$. Then $|\mathcal A|\le3$.
\end{claim}

\begin{claimproof}
We fix $s$ and proceed by induction on $h-s$. We may assume that
$\mathcal A\ne\varnothing$. Let $k=2^h$.

Suppose first that $h\in\{s,s+1\}$. If $h=s$, let $\mathcal I=\{[k]\}$.
If $h=s+1$, then $D=Q^d$ for some $d\in\{0,\ldots,k\}$. In this case,
let $\mathcal I$ consist of the nonempty intersections of a half of $[k]$
with one of $\{1,\ldots,d\}$ and $\{d+1,\ldots,k\}$. Since
$\{1,\ldots,k/2\}$ and $\{1,\ldots,d\}$ are nested, $|\mathcal I|\le3$.

No spoke with both ends in $\pi^{-1}(V(R))$ joins layers whose indices
belong to distinct members of $\mathcal I$. This is immediate if $h=s$
and follows from R3 if $h=s+1$. Thus, by connectivity, for each
$A\in\mathcal A$ there exists $I_A\in\mathcal I$ such that
$A\subseteq\bigcup_{i\in I_A}V(L_i)$.

Suppose that $I_A=I_B$ for distinct $A,B\in\mathcal A$.
The ends of every image of $D$ lie on opposite sides of $Z(D)$.
Since $\pi(A)=V(R)$, it follows that $A$ meets both $U^-(D)$ and $U^+(D)$.
By~\eqref{eq:separation}, there exists $z\in A\cap Z(D)$. As $\pi(B)=V(R)$,
there exists $z'\in B$ with $\pi(z')=\pi(z)$. If $h=s$, then $zz'$ is
a spoke by R2. If $h=s+1$, then R2 in $G_s$ gives the corresponding spoke,
which is copied by R3 since the two layer indices belong to $I_A$.
In either case $zz'\in E(G_h)$, contrary to the anticompleteness of $A$
and $B$. Hence $|\mathcal A|\le|\mathcal I|\le3$.

Now assume that $h\ge s+2$. Since $\lambda(v)<h$ for every $v\in C$,
it follows from R1, R3 and the connectedness of $C$ that for some
$b\in\{0,k/2\}$ and $d\in\{0,\ldots,k\}$,
\[
 C\subseteq\bigcup_{i=b+1}^{b+k/2}V(Q_i^d)
 \qquad\text{or}\qquad
 C\subseteq\bigcup_{i=b+1}^{b+k/2}V(Q_i^{\prime d}).
\]
Since $C\cap Z(Q(h))=\varnothing$, by~\eqref{eq:separation} the set $C$
lies on one side of $Z(Q(h))$. Thus either $i\le d$ for every $L_i$
meeting $C$, or $i>d$ for every such $L_i$. Let $\varphi=\varphi_{b,d}$.
For distinct $u,v\in C$, we have
\[
 uv\in E(G_h)\quad\Longleftrightarrow\quad
 \varphi^{-1}(u)\varphi^{-1}(v)\in E(G_{h-1}),
\]
by R1 if $u,v$ belong to the same layer and by R3 otherwise.

Let $X\in\{Q_1^d,Q_1^{\prime d}\}$ be such that $\pi(C)\subseteq V(X)$, and
let $\widetilde X$ be the corresponding path $Q_1$ or $Q'_1$ in $G_{h-1}$.
Let $\widetilde\pi$ denote the projection in $G_{h-1}$. By definition,
$\varphi^{-1}$ preserves levels and
\[
 \widetilde\pi(\varphi^{-1}(v))=\zeta_{X,\widetilde X}(\pi(v))
 \qquad(v\in C).
\]
Since $\mathcal A\ne\varnothing$, we have $R\subseteq X$. Thus the sets
$\varphi^{-1}(A)$, $A\in\mathcal A$, are pairwise anticomplete connected
subsets of the connected set $\varphi^{-1}(C)$, all projecting onto the
same recursive copy $\zeta_{X,\widetilde X}(R)$ of $Q(s)$. The inductive
hypothesis gives $|\mathcal A|\le3$. The claim follows.
\end{claimproof}

Suppose for a contradiction that $(\{x,y\},\mathcal L)$ is a
$(2,7)$-constellation in $G=G_h$. Each of $x,y$ has at least seven
neighbors, of which only two are layer neighbors. Thus both are centers
of level at least two, since every star of level one has at most one edge.
By symmetry, we may assume that $p=\lambda(x)\le\lambda(y)$. Let $a=\pi(x)$
and let
\[
 S=N_G[x]\cap\pi^{-1}(a)
 \qquad\text{and}\qquad
 W=\{v\in V(G):\lambda(v)\ge p\}\setminus S.
\]
Since $xy\notin E(G)$, we have $x\in S$ and $y\in W$. No spoke leaves $S$,
and by R1 every layer neighbor of a vertex in $S$ has level zero.
Consequently $S$ and $W$ are anticomplete.

By R1, the components of $L_1\setminus\{v\in V(L_1):\lambda(v)\ge p\}$
are precisely the images of the members of $\mathcal D_{p-1}$ in $Q_1$
and $Q'_1$. Let $R_1,R_2$ be the two such components adjacent to $a$
(see Figure~\ref{fig:blue}). In particular, if $p=h+1$, then
$\{R_1,R_2\}=\{Q_1,Q'_1\}$.

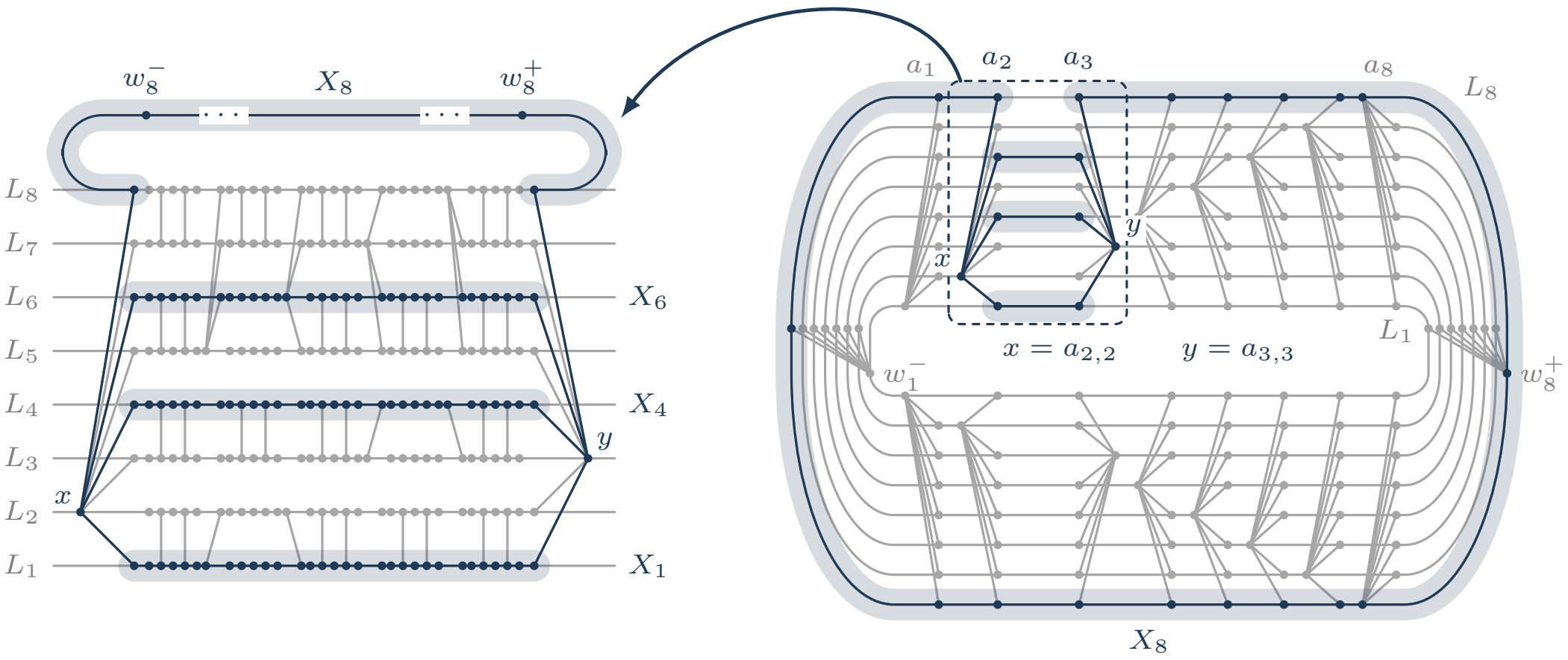
\begin{figure}[t]
\centering
\begin{tikzpicture}[manuscript graph,x=1bp,y=1bp,
  folding spoke/.style={draw=black!35},column spoke/.style={draw=black!35},
  small spoke/.style={draw=black!35},
  selected edge/.style={draw=graphblue},
  selected label/.style={text=graphblue,inner sep=3pt},scale=0.75]
  \def\heightoflayer#1{15+10*(#1-1)}
  \begin{scope}[xscale=.94]
  \eightlayers{91}{black!35}{black!35}
  \colorlet{columnink}{black!35}
  \foreach \sign in {1,-1}{
    \begin{scope}[yscale=\sign]
      \foreach \s/\a/\b in {1/-87/-75,2/-67/-54,3/-12/-25,4/-4/8,
                              5/16/28,6/36/48,7/56/68,8/76/88}{
        \columnstar{\s}{\a}{\b}
      }
    \end{scope}
  }
  \node[above,graph label,inner sep=5pt] at (-81,85) {$a_1$};
  \node[above,graph label,inner sep=5pt] at (82,85) {$a_8$};

  \def\longarc{(-54,85)--(-91,85)
    arc[start angle=90,end angle=180,x radius=36.5bp,y radius=77.5bp]
    --(-127.5,-7.5)
    arc[start angle=180,end angle=270,x radius=36.5bp,y radius=77.5bp]
    --(91,-85)
    arc[start angle=270,end angle=360,x radius=36.5bp,y radius=77.5bp]
    --(127.5,7.5)
    arc[start angle=0,end angle=90,x radius=36.5bp,y radius=77.5bp]
    --(-25,85)}
  \draw[graph band=graphblue] \longarc;
  \draw[selected edge] \longarc;
  \coordinate (x) at (-67,25);
  \coordinate (y) at (-12,35);
  \foreach \i in {1,4,6}{
    \draw[graph band=graphblue] (-54,{\heightoflayer{\i}})--(-25,{\heightoflayer{\i}});
    \draw[selected edge] (-54,{\heightoflayer{\i}})--(-25,{\heightoflayer{\i}});
  }
  \foreach \i in {1,4,6,8}{
    \draw[selected edge] (x)--(-54,{\heightoflayer{\i}}) (y)--(-25,{\heightoflayer{\i}});
    \foreach \u in {-54,-25}
      \node[graph vertex,fill=graphblue] at (\u,{\heightoflayer{\i}}) {};
  }
  \foreach \sign in {1,-1}
    \foreach \u in {-75,8,28,48,68,76}
      \node[graph vertex,fill=graphblue] at (\u,85*\sign) {};
  \foreach \u in {-54,-25}
    \node[graph vertex,fill=graphblue] at (\u,-85) {};
  \foreach \v in {left8,right8,x,y}
    \node[graph vertex,fill=graphblue] at (\v) {};
  \node[above,selected label,inner sep=7pt] at (-54,85) {$a_2$};
  \node[above,selected label,inner sep=7pt] at (-25,85) {$a_3$};
  \node[below,selected label,inner sep=6pt] at (0,-85) {$X_8$};
  \node[text=graphblue] at (0,-1) {$x=a_{2,2}\qquad y=a_{3,3}$};
  \draw[graph guide=graphblue] (-71.5,9)--(-71.5,90.5)--(-8,90.5)--(-8,9)--cycle;
  \coordinate (detailframe) at (-67.25,90.5);
  \node[above left,selected label,fill=white,inner sep=1pt,
    xshift=-1.1bp,yshift=1.2bp] at (x) {$x$};
  \node[above right,selected label,fill=white,inner sep=1pt,
    xshift=1.1bp,yshift=1.2bp] at (y) {$y$};
  \end{scope}

  \begin{scope}[shift={(-273,0)}]
    \coordinate (enlargement) at (96,78);
    \coordinate (u) at (-85,-54);
    \coordinate (v) at (85,-36);
    \foreach \i in {1,...,8}{
      \pgfmathsetmacro{\r}{18*\i-90}
      \coordinate (l\i) at (-67,\r);
      \coordinate (r\i) at (67,\r);
      \draw[black!35] (-94,\r)--(94,\r);
      \node[left,graph label] at (-94,\r) {$L_\i$};
      \ifnum\i=2\relax\else
        \draw[black!35] (u)--(l\i);
        \node[graph vertex,fill=black!35] at (l\i) {};
      \fi
      \ifnum\i=3\relax\else
        \draw[black!35] (v)--(r\i);
        \node[graph vertex,fill=black!35] at (r\i) {};
      \fi
    }

    \compactviewfalse
    \colorlet{copyink}{black!35}
    \foreach \bottom/\split in {-72/2,0/0}{
      \begin{scope}[shift={(-62,\bottom)},y=18bp]
        \fourcopies{4}{27}{5}{\split}
      \end{scope}
    }

    \foreach \i in {1,4,6}{
      \draw[graph band=graphblue] (l\i)--(r\i);
      \draw[selected edge] (l\i)--(r\i);
      \pgfmathsetmacro{\r}{18*\i-90}
      \foreach \d in {0,...,4}
        \foreach \j in {0,...,4}
          \node[graph vertex,fill=graphblue] at ({-62+27*\d+4*\j},\r) {};
      \foreach \s in {1,...,4}
        \node[graph vertex,fill=graphblue]
          at ({-62+27*(\s-.5)+8+(\s==mod(\i-1,4)+1 ? -2.5 : 2.5)},\r) {};
      \node[right,selected label] at (94,\r) {$X_\i$};
    }
    \def\returnpath{(l8)--(-91,54)--(-91,79)--(91,79)--(91,54)--(r8)}
    \draw[graph band=graphblue,rounded corners=10bp] \returnpath;
    \draw[selected edge,rounded corners=10bp] \returnpath;
    \foreach \a in {-37,37}
      \node[fill=white,text=graphblue,inner sep=.55pt] at (\a,79) {$\cdots$};
    \foreach \a in {-63,63}
      \node[graph vertex,fill=graphblue] at (\a,79) {};
    \node[above,selected label,inner sep=5pt] at (-63,79) {$w_8^-$};
    \node[above,selected label,inner sep=5pt] at (63,79) {$w_8^+$};
    \node[above,selected label,inner sep=5pt] at (0,79) {$X_8$};
    \foreach \i in {1,4,6,8}{
      \draw[selected edge] (u)--(l\i) (v)--(r\i);
      \node[graph vertex,fill=graphblue] at (l\i) {};
      \node[graph vertex,fill=graphblue] at (r\i) {};
    }
    \foreach \c in {u,v}
      \node[graph vertex,fill=graphblue] at (\c) {};
    \node[above left,selected label,inner sep=1.8pt] at (u) {$x$};
    \node[above right,selected label,inner sep=1.8pt] at (v) {$y$};
  \end{scope}
  \draw[graphblue,line width=.9pt,-latex] (detailframe)
    .. controls (-75,127) and (-146,120) .. (enlargement);
\end{tikzpicture}
\caption{A $(2,4)$-constellation in $G_3$. The paths $X_1,X_4,X_6$ leave $S$ to the right and $X_8$ to the left.}\label{fig:blue}
\end{figure}

For each $L\in\mathcal L$, the graph $G[V(L)\cup\{x,y\}]$ is connected,
since $L$ contains a neighbor of each of $x,y$. In this graph, choose
a shortest path $X_L$ with one end $u_L\in S$ and the other $v_L\in W$.
Then $X_L$ is an $(S,W)$-path in $G$.
Let $X_L^*=V(X_L)\setminus\{u_L,v_L\}$. Since $S$ and $W$ are anticomplete
and $X_L$ meets $S\cup W$ only in its ends, we have
$
 \varnothing\ne X_L^*\subseteq V(L)\cap\{v\in V(G):\lambda(v)<p\}.
$
We claim that for every $L\in\mathcal L$,
$
 \pi(X_L^*)\in\{V(R_1),V(R_2)\}.
$
Indeed, if $\pi(v_L)=a$, then $v_L\notin N_G[x]$ and $\lambda(v_L)=p$.
But $S\cup V(X_L)$ is connected, contains $x,v_L$ and has no vertex of
level greater than $p$, contrary to~\cref{cl:return}. Thus $\pi(v_L)\ne a$.
Since the ends of every spoke have the same level, the first and last
edges of $X_L$ are layer edges. Hence $\pi(X_L^*)$ is a connected subset
of $V(L_1)$ whose vertices have level less than $p$ and which has two
distinct neighbors $a,\pi(v_L)$ of level at least $p$. As $L_1$ is a cycle,
these are the only neighbors of $\pi(X_L^*)$ in $L_1$. Thus $\pi(X_L^*)$
is the vertex set of a component of $L_1\setminus\{v\in V(L_1):\lambda(v)\ge p\}$
adjacent to $a$, as claimed.

Finally, let $C=S\cup\bigcup_{L\in\mathcal L}X_L^*$. Since $S$ is connected
and each $X_L^*$ has a neighbor in $S$, the set $C$ is connected.
Every vertex of $C$ has level at most $p$, and the sets $X_L^*$,
$L\in\mathcal L$, are pairwise anticomplete. Applying~\cref{cl:three-projections}
to $C$ with $s=p-1$, we obtain
\[
 7=|\mathcal L|
 =\sum_{i=1}^2\bigl|\{L\in\mathcal L:\pi(X_L^*)=V(R_i)\}\bigr|
 \le 2\cdot3=6,
\]
a contradiction.
\end{proof}

\section{Proof of~\cref{thm:main}}\label{sec:mainproof}
We shall now prove~\cref{thm:main}.
Recall that $\cC_t$ is the class of graphs
with neither $K_{t,t}$ nor $W_{t,t}$ as an induced minor.

\mainthm*

\begin{proof}
We use the graphs $G_h$ constructed in~\cref{sec:construction}
and let $n_h=|V(G_h)|$. Let $c_{\ref{thm:main}}=\max\{c_{\ref{lem:wall}},c_{\ref{lem:biclique}}\}$.
By Lemmas~\ref{lem:wall} and~\ref{lem:biclique}, $G_h\in\cC_t$ for every $h\in\mathbb N$
and every integer $t\ge c_{\ref{thm:main}}$.

Each $G_h$ is triangle-free. Indeed, let $uv$ be an edge of a layer $L_i$ of $G_h$.
By R1, one end, say $u$, lies in a copy of $Q(0)$. By R2 and R3, $N_{G_h}(u)\subseteq N_{L_i}(u)$.
Since $L_i$ is an induced cycle of length at least four, $N_{G_h}(u)\cap N_{G_h}(v)=\varnothing$.
Thus any triangle in $G_h$ would consist of spokes, which form a forest.

Fix $h\in\mathbb N$, let $k=2^h$ and let $(T,\beta)$ be a tree decomposition of $G_h$.
For $i\in[k]$, let $T_i$ be the subtree of $T$ induced by the nodes whose bags meet $Q_i$.
By R2, $a_{i,i}a_{i,j}\in E(G_h)$ for $1\le i<j\le k$, so $T_i$ meets $T_j$.
By the Helly property, there exists $x\in\bigcap_{i=1}^k V(T_i)$.
Choose $v_i\in\beta(x)\cap V(Q_i)$ for each $i\in[k]$ and let $X=\{v_1,\ldots,v_k\}$.
All edges of $G_h[X]$ are spokes, so $G_h[X]$ is a forest.
Thus $\alpha(G_h[\beta(x)])\ge\alpha(G_h[X])\ge |X|/2=2^{h-1}$, and hence $\ta(G_h)\ge2^{h-1}$.

Conversely, for $1\le j\le |Q(h)|$, let $X_j$ consist of the $j$th vertices of all $Q_i,Q'_i$ in their
prescribed orders. Let $X_0=W^-$ and $X_{|Q(h)|+1}=W^+$. Each spoke lies in some $X_j$
and each layer edge joins consecutive sets. Thus the bags $X_j\cup X_{j+1}$, in order,
form a path decomposition of $G_h$. Since each $X_j$ meets each layer in at most two vertices,
$\ta(G_h)\le \max_j |X_j\cup X_{j+1}|\le4\cdot 2^h$. Hence
\[
 2^{h-1}\le\ta(G_h)\le 2^{h+2}.
\]

By R1, $|Q(0)|=1$ and $|Q(q)|+1=(2^q+1)(|Q(q-1)|+1)$ for $q\ge1$. Thus
\[
 n_h=2^{h+1}(|Q(h)|+1)=2^{h+2}\prod_{q=1}^h(2^q+1)
 \qquad\text{and}\qquad
 \log n_h=\tfrac12 h^2+O(h).
\]
In particular, $n_h\to\infty$ and $\sqrt{2\log n_h}=h+O(1)$, so
$2^{\sqrt{2\log n_h}}=\Theta(2^h)$. Together with the bounds on $\ta(G_h)$, this gives
$\ta(G_h)=\Theta\bigl(2^{\sqrt{2\log n_h}}\bigr)$.
\end{proof}

Finally, we prove~\cref{cor:ccfl}, which we restate for convenience.

\ccflcor*

\begin{proof}
Fix $t$ and $d$ as in the statement, and let $G_1,G_2,\ldots$ be the graphs given
by~\cref{thm:main}. Each $G_h$ lies in $\cC_t$, and it is $K_t$-free, since it is
triangle-free and $t\ge3$. As $\ta(G)\le\tw(G)+1$ for every graph $G$, \cref{thm:main} gives
\[
 \tw(G_h)\ge\ta(G_h)-1=\Omega\bigl(2^{\sqrt{2\log n_h}}\bigr).
\]
Since $2^{\sqrt{2\log n}}$ grows faster than every power of $\log n$, we obtain
$\tw(G_h)>(\log n_h)^d$ for all large $h$. As $n_h\to\infty$, the corollary follows.
\end{proof}

\section{An even-hole-free variant of layered wheels}\label{sec:lw}

In the proof of Theorem~\ref{thm:main}, we used the fact that the spokes
of $G_h$ form a forest. In this section we construct graphs in which
the neighbors of a vertex in the preceding layers form a clique.
We use these graphs to answer in the negative the questions of Chudnovsky and
Trotignon in~\cite{ct} (see~\cref{ques:linear-twomega} from~\cref{sec:introduction}) and refute the conjecture of Hajebi in~\cite{HajebiEHF} (see~\cref{ques:EHfreeK4}~from~\cref{sec:introduction}).

\subsection{The construction}\label{subsec:lw-rules}
Following Chudnovsky and Trotignon~\cite{ct}, we say that a function $f$
from the positive integers to the positive integers is \emph{slow} if
$f(i)=i$ for $i\in[3]$ and $f(i)\le f(i+1)\le f(i)+1$ for every $i\ge1$.

Let $n\ge1$ be an integer and let $f$ be slow. We construct $\cE_n(f)$
on $n$ disjoint induced cycles $L_1,\ldots,L_n$, called \emph{layers}.
As in Section~\ref{sec:construction}, the edges of the layers are
\emph{layer edges}, and the edges between layers are \emph{spokes}.
Each layer has a first vertex and a direction. Let $V_0=\varnothing$.
For $i\in[n]$ and $u\in V(L_i)$, let
\[
 V_i=\bigcup_{j=1}^i V(L_j),\qquad
 A(u)=N^\uparrow(u)=N(u)\cap V_{i-1},\qquad C(u)=A(u)\cup\{u\}.
\]
Let $\eta_i=\max\{4,f(i)\}$. The set $C(u)$ will be a clique
of size at most $\eta_i$ for every $u\in V(L_i)$.

Let $L_1$ be a cycle of length five. Fix a first vertex and a direction
on $L_1$. If $n=1$, we stop here. Suppose that $1\le i<n$ and that
$\cE_i(f)$ has been constructed. Write $L_i=u_1\cdots u_mu_1$ in the
given order, with subscripts taken modulo $m$. Order $V_i$ by increasing
layer index and, within each layer, by the given order.
To obtain $L_{i+1}$ and the spokes from $L_{i+1}$ to $V_i$, we use
the following rules R1, R2 and R3.

\begin{itemize}[leftmargin=2em,itemsep=.9ex]
\item[\textbf{R1}] \emph{Spokes from a clique.}
For each $u\in V(L_i)$, let $A=A(u)$ and $C=C(u)$. We say that
$u$ is \emph{full} if $|C|=\eta_{i+1}$. In this case, write
$A=\{a_1,\ldots,a_s\}$ in the order of $V_i$ and let
\[
 (b_1,\ldots,b_d)=\left\{\begin{array}{ll}
 (a_1,\ldots,a_s,u)     &\text{if }s\text{ is even},\\
 (a_1,\ldots,a_s,a_1,u) &\text{if }s\text{ is odd}.
 \end{array}\right.
\]
For $r\in[d]$ let $B_{2r-1}=\{b_r\}$ and $B_{2r}=C\setminus\{b_r\}$.

Take an ordered tuple $R(u)=(x_1,\ldots,x_p)$ of new vertices of
$L_{i+1}$, where $p$ and the neighbors of $x_1,\ldots,x_p$ in $V_i$
are given by
\begin{equation}\label{eq:lw-r1}
 (A(x_1),\ldots,A(x_p))=
 \left\{\begin{array}{ll}
 (C) &\text{if } A=\varnothing,\\
 (A,C,A) &\text{if } A\ne\varnothing,\ |C|<\eta_{i+1},\\
 (A,B_1,\ldots,B_{2d},A) &\text{if } |C|=\eta_{i+1}.
 \end{array}\right.
\end{equation}
All the vertices so obtained are distinct. We write $x\in R(u)$ if $x$ is a
term of $R(u)$. By~\eqref{eq:lw-r1},
if $u$ is full, then for every $z\in C(u)$ there exists $x\in R(u)$
with $A(x)=C(u)\setminus\{z\}$.

\item[\textbf{R2}] \emph{Spokes from a layer edge.}
For each $j\in[m]$, take two new vertices $s_j^-,s_j^+$ of $L_{i+1}$
and let
\[
                      A(s_j^-)=A(s_j^+)=\{u_j,u_{j+1}\}.
\]
Thus each edge of $L_i$ gives two common neighbors of its ends on $L_{i+1}$.

\item[\textbf{R3}] \emph{The next layer.}
Let $v_1,\ldots,v_q$ be the vertices obtained by R1 and R2, in the order
\[
 R(u_1),\ s_1^-,s_1^+,\ R(u_2),\ s_2^-,s_2^+,\ \ldots,\
 R(u_m),\ s_m^-,s_m^+.
\]
Let $v_{q+1}=v_1$. For $j\in[q]$, join $v_j$ to $v_{j+1}$ by a
path $X_j$ of length
\[
 |E(X_j)|=\left\{\begin{array}{ll}
 2 &\text{if }A(v_j)\cap A(v_{j+1})=\varnothing,\\
 3 &\text{if }A(v_j)\cap A(v_{j+1})\ne\varnothing.
 \end{array}\right.
\]
The interiors of the paths $X_1,\ldots,X_q$ are pairwise disjoint
and consist of new vertices with no neighbors in $V_i$.
Let $L_{i+1}=\bigcup_{j=1}^qX_j$, with first vertex $v_1$ and
direction from $v_1$ to $v_2$ along $X_1$.
\end{itemize}

For $1\le i<n$, let $F_i=\{xy:x\in V(L_{i+1}),\ y\in A(x)\}$ be the
set of spokes obtained by R1 and R2 at step $i$. We define
\[
 \cE_n(f)=\left\{\begin{array}{ll}
 L_1 &\text{if } n=1,\\[2pt]
 \bigl(V_n,\, E(\cE_{n-1}(f))\cup E(L_n)\cup F_{n-1}\bigr)
     &\text{if } n\ge2.
 \end{array}\right.
\]

\begin{figure}[t]
\centering
\begin{tikzpicture}[manuscript graph,
  zoom/.style={->,>=stealth,line width=.7pt},
  earlier/.style={draw=black!62},
  chosen/.style={draw=graphblue,line width=.75pt}, scale= 0.8]
  \begin{scope}[shift={(11.75,1.98)}]
    \foreach \i in {0,...,4}
      \coordinate (u\i) at ({156+72*\i}:1.07);
    \foreach \i in {0,...,44}
      \coordinate (v\i) at ({156+8*\i}:2.24);
    \draw[graph band=graphgreen] (v2)--(v3)--(v4);
    \foreach \i in {0,...,4}{
      \foreach \d in {-6,-3,0,3,6}{
        \pgfmathtruncatemacro{\j}{mod(9*\i+\d+45,45)}
        \draw[earlier] (u\i)--(v\j);
      }
    }
    \draw (u0)--(u1)--(u2)--(u3)--(u4)--cycle;
    \draw (v0) \foreach \i in {1,...,44}{--(v\i)} --cycle;
    \draw[chosen] (u0)--(v3)--(u1);
    \foreach \i in {0,...,4}\node[graph vertex] at (u\i) {};
    \foreach \i in {0,...,44}\node[graph vertex] at (v\i) {};
    \node[graph vertex,fill=graphblue] at (v3) {};
    \node[right,inner sep=3pt] at (u0) {$a$};
    \node[above right,inner sep=2pt] at (u1) {$b$};
    \node[inner sep=0pt,text=graphblue] at (-1.86,.00) {$c$};
    \node[graph label] at (0,0) {$L_1$};
    \node[right,graph label] at (2.24,0) {$L_2$};
    \draw[graph guide=graphgreen] (-2.38,-.45) rectangle (-2.07,.45);
    \coordinate (focus) at (-2.38,0);
  \end{scope}

  \begin{scope}[shift={(4.12,.15)}]
    \coordinate (a) at (-1.86,0);
    \coordinate (b) at (1.86,0);
    \coordinate (c) at (0,1.52);
    \coordinate (cm) at (-3.13,1.52);
    \coordinate (cp) at (3.13,1.52);
    \foreach \i in {0,...,16}
      \coordinate (t\i) at ({.46*(\i-8)},3.8);
    \draw[black!35] (-3.94,3.8)--(3.94,3.8)
                    (-3.94,1.52)--(3.94,1.52) (-3.94,0)--(3.94,0);
    \draw[graph band=graphgreen] (cm)--(cp);
    \draw[graph band=graphgreen] (t5)--(t11);
    \draw (a)--(b) (cm)--(cp) (t0)--(t16);
    \foreach \i in {5,8,11}
      \draw[earlier] (a)--(t\i)--(b);
    \draw[earlier] (t0)--(cm)--(t3) (t13)--(cp)--(t16);
    \draw[chosen] (a)--(c)--(b);
    \foreach \i in {0,3,8,13,16}
      \draw[chosen] (c)--(t\i);
    \foreach \v in {a,b,cm,cp}\node[graph vertex] at (\v) {};
    \foreach \i in {0,...,16}\node[graph vertex] at (t\i) {};
    \node[graph vertex,fill=graphblue] at (c) {};
    \node[graph vertex,fill=graphblue] at (t8) {};
    \node[below=2pt] at (a) {$a$};
    \node[below=2pt] at (b) {$b$};
    \node[below=2pt,text=graphblue] at (c) {$c$};
    \node[below=2pt] at (cm) {$c^-$};
    \node[below=2pt] at (cp) {$c^+$};
    \node[above=2pt,text=graphblue] at (t8) {$x$};
    \node[above=2pt] at (t5) {$e^-$};
    \node[above=2pt] at (t11) {$e^+$};
    \foreach \i/\y in {1/0,2/1.52,3/3.8}
      \node[left,graph label] at (-3.94,\y) {$L_\i$};
    \coordinate (target) at (3.82,1.68);
    \coordinate (source) at (.21,3.97);
  \end{scope}
  \draw[zoom,graphgreen] (focus) to[out=165,in=32] (target);
  \begin{scope}[shift={(.48,5.43)},x=.466cm]
    \foreach \j in {3,8,13,18,23}
      \draw[graph band=graphgreen] (\j,0)--++(2,0);
    \draw[black!35] (-.78,0)--(28.78,0);
    \draw (0,0)--(28,0);
    \foreach \i in {0,...,28}\node[graph vertex] at (\i,0) {};
    \foreach \i/\lab in {0/abc,3/a,5/bcx,8/b,10/acx,13/c,
                         15/abx,18/a,20/bcx,23/x,25/abc,28/abc}
      \node[above=3pt] at (\i,0) {$\lab$};
    \node[left,graph label] at (-.78,0) {$L_4$};
    \coordinate (top) at (10,-.17);
  \end{scope}
  \draw[zoom,graphblue] (source) to[out=40,in=230] (top);
\end{tikzpicture}
\caption{The graph $\cE_2(f)$ (right), the extension at $c$ (left) and $R(x)$ on $L_4$ (top).}
\label{fig:lw-overview}
\end{figure}
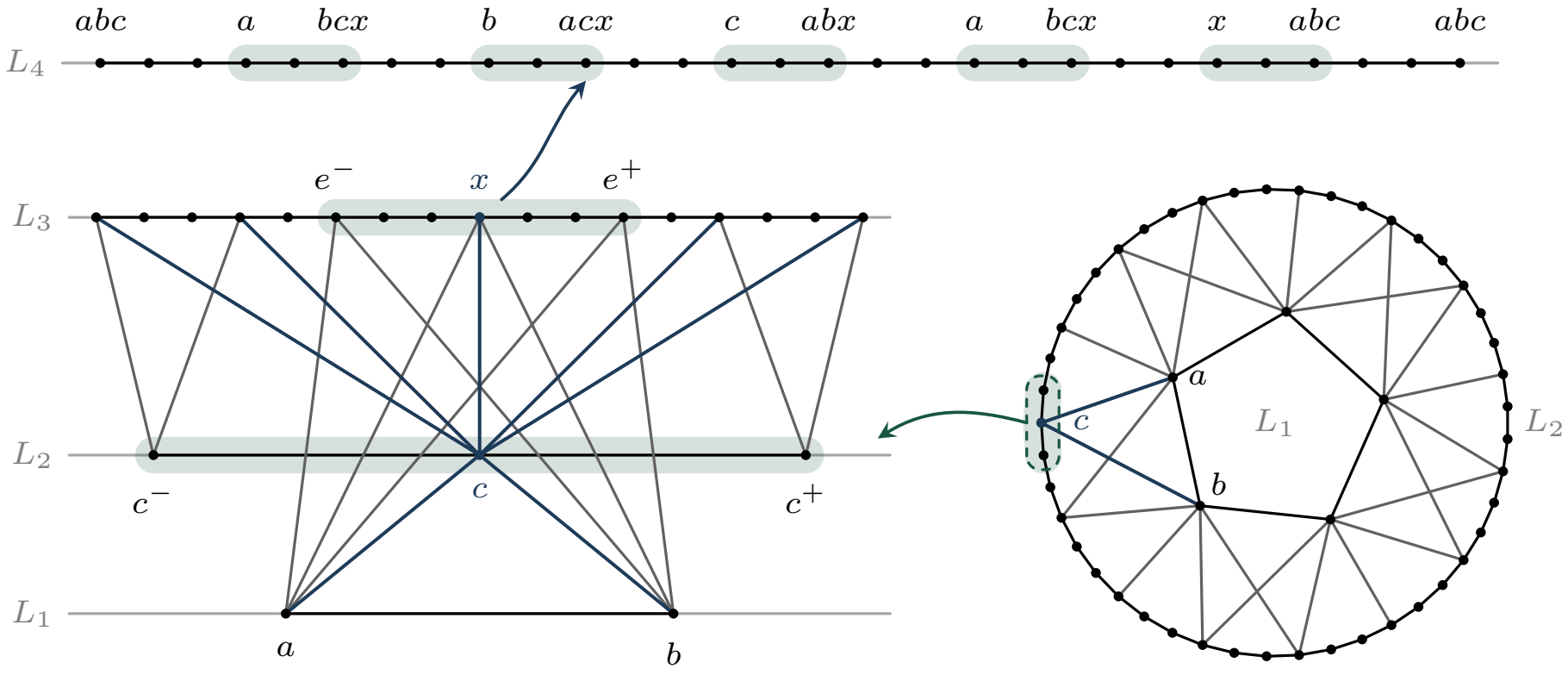

In $\cE_4(f)$, let $a,b$ be the first two vertices of $L_1$ and let $c=s_1^-$
be obtained from $ab$ by R2 (see Figure~\ref{fig:lw-overview}).
Let $c^-,c^+$ be the layer neighbors of $c$, in the order $c^-,c,c^+$.
By R1, $R(c)=(e^-,x,e^+)$, where
\[
                 A(e^-)=A(e^+)=\{a,b\},\qquad A(x)=\{a,b,c\}.
\]
Since $\eta_4=4$, $x$ is full and $(b_1,\ldots,b_d)=(a,b,c,a,x)$
in~\eqref{eq:lw-r1}. The labels above the terms $v$ of $R(x)$ give
$A(v)$, with $abc$ standing for $\{a,b,c\}$, and similarly for the
other sets.

\medskip

\begin{remark}
Let $\ell\ge4$ and let $W_n(f,\ell)$ be the underlying graph of the
first $n$ layers of the $(f,\ell)$-layered wheel of Chudnovsky and
Trotignon~\cite[Section~2]{ct}. To obtain $W_n(f,\ell)$, start with
a cycle of length $\ell$, take $\eta_i=f(i)$, and replace~\eqref{eq:lw-r1}
by
\[
 (A(x_1),\ldots,A(x_p))=
 \left\{\begin{array}{ll}
 (C) &\text{if } |C|<f(i+1),\\
 (C\setminus\{a_1\},\ldots,C\setminus\{a_s\})
     &\text{if } |C|=f(i+1).
 \end{array}\right.
\]
Omit R2, concatenate $R(u_1),\ldots,R(u_m)$ in R3 and take each joining
path to be of length $\ell-2$.
Thus every term of $R(u)$ is adjacent to $u$.
In our construction, if $u$ is full, we may omit any one vertex
of $C(u)$, including $u$ itself. For every $X\subseteq V_i$, this allows us to choose
$x\in R(u)$ with $C(u)\cap X\subseteq A(x)$ whenever
$C(u)\nsubseteq X$. The two common neighbors in R2 and the choice
of lengths in R3 will be used to exclude even holes.
\end{remark}

\medskip
For every integer $i\ge1$, let
\[
         f_*(i)=i-\lfloor i/4\rfloor,\qquad
         f_4(i)=\min\{4,f_*(i)\}.
\]
Both functions are slow. We prove the following.

\refutionofthetwo*

Throughout Section~\ref{sec:lw}, let $G=\cE_n(f)$.
We first verify by induction on $i$ that for every $u\in V(L_i)$,
$C(u)$ is a clique of size at most $\eta_i$. This is clear for $i=1$.
Suppose that $i<n$ and the assertion holds for $i$. Since
$\eta_i\le\eta_{i+1}$, the cases in R1 are exhaustive. Moreover,
for every $u\in V(L_i)$,
\begin{equation}\label{eq:lw-containment}
 A(x)\subseteq C(u),\qquad |A(x)|<\eta_{i+1}\quad(x\in R(u)),
 \qquad \bigcup_{x\in R(u)}A(x)=C(u).
\end{equation}
Indeed, if $u$ is full, the sets $C(u)\setminus\{z\}$, $z\in C(u)$,
cover $C(u)$, and otherwise $C(u)=A(x)$ for some $x\in R(u)$.
For every other vertex $x$ of $L_{i+1}$, $A(x)$ is either empty or
the set of ends of a layer edge. Since $\eta_{i+1}\ge4$, this proves
the inductive step.

It follows from~\eqref{eq:lw-containment} that every $u\in V(L_i)$
has a neighbor in every $L_j$ with $i<j\le n$. Indeed, $u$ has a
neighbor in $R(u)$, and if $v\in V(L_j)$ is a neighbor of $u$ with
$i<j<n$, then $u\in C(v)$ and so $u$ has a neighbor in $R(v)$.
Thus contracting the layers gives a $K_n$ minor of $G$. In particular,
$\tw(G)\ge n-1$.

\subsection{Excluding even holes}\label{subsec:lw-holes}
We adapt the argument of Sintiari and Trotignon~\cite[Theorem~3.10]{st}.
The pairs $s_j^-,s_j^+$ play the role of the shared parts in
their Construction~3.6.

For distinct $v,w$ on a layer $L$, let $vLw$ be the path from $v$ to
$w$ in the given direction, and write $\ell(vLw)=|E(vLw)|$.
For a subgraph $J$ of $G$ and $x\in V(G)$ let $N_J(x)=N_G(x)\cap V(J)$.

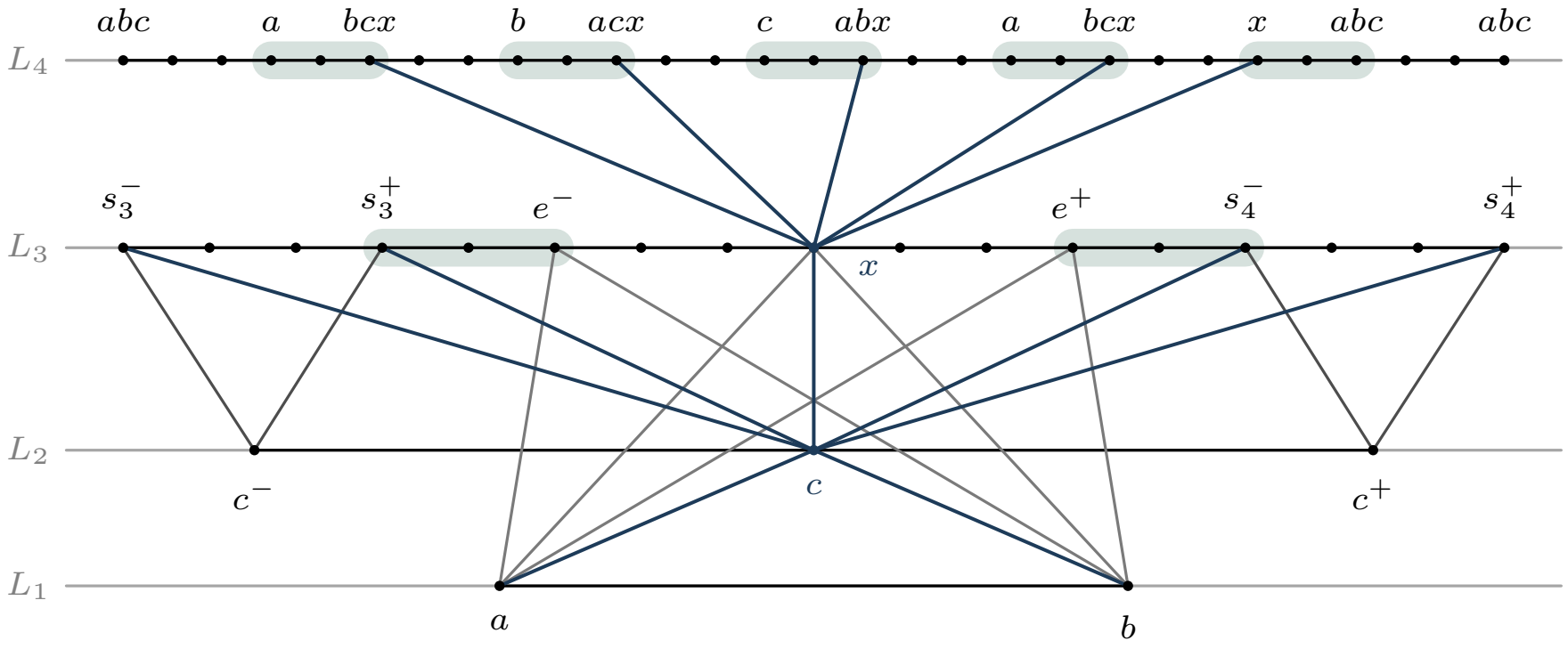
\begin{figure}[t]
\centering
\begin{tikzpicture}[manuscript graph,
  chosen/.style={draw=graphblue,line width=.75pt}, scale=0.8]
  \begin{scope}[x=.801cm]
    \coordinate (a) at (4.36,0);
    \coordinate (b) at (11.64,0);
    \coordinate (c) at (8,1.26);
    \coordinate (cm) at (1.52,1.26);
    \coordinate (cp) at (14.48,1.26);
    \foreach \i in {0,...,16} \coordinate (t\i) at (\i,3.14);
    \draw[black!35] (-.66,3.14)--(16.66,3.14)
                    (-.66,1.26)--(16.66,1.26) (-.66,0)--(16.66,0);
    \draw[graph band=graphgreen] (t3)--(t5) (t11)--(t13);
    \draw (a)--(b) (cm)--(cp) (t0)--(t16);
    \foreach \i in {5,8,11}
      \draw[black!52] (a)--(t\i)--(b);
    \draw[black!70] (t0)--(cm)--(t3) (t13)--(cp)--(t16);
    \draw[chosen] (a)--(c)--(b);
    \foreach \i in {0,3,8,13,16}
      \draw[chosen] (c)--(t\i);
    \foreach \v in {a,b,cm,cp} \node[graph vertex] at (\v) {};
    \foreach \i in {0,...,16}\node[graph vertex] at (t\i) {};
    \foreach \v in {c,t8}\node[graph vertex,fill=graphblue] at (\v) {};
    \node[below=2pt] at (a) {$a$};
    \node[below=2pt] at (b) {$b$};
    \node[below=2pt,text=graphblue] at (c) {$c$};
    \node[below=2pt] at (cm) {$c^-$};
    \node[below=2pt] at (cp) {$c^+$};
    \node[inner sep=0pt,text=graphblue] at (8.64,2.95) {$x$};
    \foreach \i/\lab in {0/s_3^-,3/s_3^+,5/e^-,11/e^+,13/s_4^-,16/s_4^+}
      \node[above=2pt] at (t\i) {$\lab$};
    \foreach \i/\y in {1/0,2/1.26,3/3.14}
      \node[left,graph label] at (-.66,\y) {$L_\i$};
  \end{scope}
  % The 28 edges from the first to the last term of R(x).
  \begin{scope}[x=.457714cm,yshift=4.88cm]
    \foreach \j in {3,8,13,18,23}
      \draw[graph band=graphgreen] (\j,0)--++(2,0);
    \draw[black!35] (-1.155,0)--(29.155,0);
    \draw (0,0)--(28,0);
    \foreach \j in {5,10,15,20,23}\draw[chosen] (t8)--(\j,0);
    \foreach \i in {0,...,28} \node[graph vertex] at (\i,0) {};
    \foreach \i/\lab in {0/abc,3/a,5/bcx,8/b,10/acx,13/c,
                         15/abx,18/a,20/bcx,23/x,25/abc,28/abc}
      \node[above=2pt] at (\i,0) {$\lab$};
    \node[left,graph label] at (-1.155,0) {$L_4$};
  \end{scope}
\end{tikzpicture}
\caption{The arc $Y_4$ for $u_4=c$ and the extension at $x$. The paths of length two in R3 are green.
On $L_4$ only the spokes from $x$ are drawn.}
\label{fig:lw-extension}
\end{figure}

Fix $1\le i<n$, and write $L_i=u_1\cdots u_mu_1$ and $L=L_{i+1}$.
For $j\in[m]$, let $A_j=A(u_j)$, $C_j=C(u_j)$ and let $e_j^-,e_j^+$
be the first and last terms of $R(u_j)$, respectively. Let
\[
          Y_j=s_{j-1}^-Ls_j^+,\qquad T_j=s_{j-1}^+Ls_j^-.
\]
Thus $N_L(u_j)\subseteq V(Y_j)$, and the terms of $R(u_j)$ are
precisely the internal vertices of $T_j$ with a neighbor in $V_i$.
Also, for every edge $uv$ of a layer, at least one of $A(u),A(v)$
is empty by R3. In particular,
\begin{equation}\label{eq:lw-adjacent}
        A_j\ne\varnothing\quad\Longrightarrow\quad
        A_{j-1}=A_{j+1}=\varnothing.
\end{equation}
For instance, in Figure~\ref{fig:lw-overview}, $u_4=c$ on $L_2$. The paths
$s_3^+Le_4^-$ and $e_4^+Ls_4^-$ on $L=L_3$ have length two
(see Figure~\ref{fig:lw-extension}).

\begin{lemma}\label{lem:lw-parity}
Let $j\in[m]$ and let $v,w\in V(Y_j)$, with $v$ preceding $w$ on $Y_j$.
Then the following hold.
\begin{enumerate}[label=\textup{(\roman*)},leftmargin=2em,itemsep=.4ex]
\item If $x\in C_j$ and $N_{vLw}(x)=\{v,w\}$, then $\ell(vLw)$ is odd.
\item If $x,y\in C_j$ and $N_{vLw}(x)=\{v\}$, $N_{vLw}(y)=\{w\}$,
then $\ell(vLw)=2$.
\item $T_j$ has even length. If $A_j\ne\varnothing$, then
$\ell(s_{j-1}^+Le_j^-)=\ell(e_j^+Ls_j^-)=2$.
\end{enumerate}
In particular, every layer of $G$ has odd length.
\end{lemma}

\begin{proof}
Suppose first that $A_j=\varnothing$. Then $C_j=\{u_j\}$, and the
neighbors of $u_j$ in $Y_j$ are
$s_{j-1}^-,s_{j-1}^+,e_j^-,s_j^-,s_j^+$, in this order.
By R3, consecutive vertices in this list are at distance three on $Y_j$.
This proves \textup{(i)}--\textup{(iii)}.

So assume that $A_j\ne\varnothing$. For $z\in V(Y_j)$ let
$B(z)=A(z)\cap C_j$. We partition the vertices of $T_j$ with
neighbors in $V_i$, in order, into tuples $D_0,\ldots,D_{d+1}$.
Let
\[
          D_0=(s_{j-1}^+,e_j^-),\qquad D_{d+1}=(e_j^+,s_j^-).
\]
If $u_j$ is not full, let $d=1$ and let $D_1$ consist of the middle
term of $R(u_j)$. Otherwise, with $b_1,\ldots,b_d$ as in R1, let
$D_r=(z_r,z'_r)$ consist of terms $2r$ and $2r+1$ of $R(u_j)$,
respectively, for $r\in[d]$. Thus
\[
               B(z_r)=\{b_r\},\qquad B(z'_r)=C_j\setminus\{b_r\}.
\]
In either case $d$ is odd and every vertex of $C_j$ has exactly one
neighbor in each $D_r$. The two terms of each $D_r$ of size two are at distance two
on $Y_j$, by R3.

We claim that if $z$ is the last term of $D_r$ and $z'$ the first
term of $D_{r+1}$, then one of $B(z),B(z')$ contains the other.
This is immediate if $u_j$ is not full. Otherwise the ordered pair
$(B(z),B(z'))$ is
\[
 \left\{\begin{array}{ll}
 (A_j,\{b_1\}) &\text{if }r=0,\\
 (C_j\setminus\{b_r\},\{b_{r+1}\}) &\text{if }1\le r<d,\\
 (A_j,A_j) &\text{if }r=d.
 \end{array}\right.
\]
The claim follows since $b_1\in A_j$, $b_d=u_j$, and $b_r\ne b_{r+1}$
for $r<d$; the latter holds because $|A_j|=\eta_{i+1}-1\ge3$, as $u_j$
is full. In particular, $B(z)\cap B(z')\ne\varnothing$, so
$\ell(zLz')=3$ by R3.

Successive neighbors of $x\in C_j$ in $T_j$ are therefore at
distance $3$, $5$ or $7$. The two paths $s_{j-1}^-Ls_{j-1}^+$ and $s_j^-Ls_j^+$
have length three, and the ends of each have the same neighborhood
$\{u_j\}$ in $C_j$. This proves \textup{(i)}. Also, $T_j$ has $d+1$
paths of length three between successive tuples and a path of length
two for each pair. Since $d$ is odd, this proves \textup{(iii)}.

Finally, let $v,w,x,y$ be as in \textup{(ii)}. Neither $v$ nor $w$
can be an end of $Y_j$, by the equality of neighborhoods just observed.
If $v,w$ belong to distinct tuples, these tuples are successive, since
each contains a neighbor of $x$. Moreover, $v$ is the last term of its
tuple, for otherwise the next term is adjacent to $y$. Similarly, $w$
is the first term of its tuple. But $x\in B(v)\setminus B(w)$ and
$y\in B(w)\setminus B(v)$, contrary to the claim. Thus $v,w$ form a pair at
distance two, as required.

Since the edge sets of $T_j,s_j^-Ls_j^+$, $j\in[m]$, partition $E(L)$,
we have $|V(L)|\equiv m\pmod2$. The last assertion follows by
induction, since $|V(L_1)|=5$.
\end{proof}

\begin{lemma}\label{lem:lw-even}
For every $n\ge1$ and every slow function $f$, $\cE_n(f)$ is even-hole-free.
\end{lemma}

\begin{proof}
Suppose not. Let $H$ be a shortest even hole in $G$, and let $i+1$
be maximum such that $V(H)\cap V(L_{i+1})\ne\varnothing$.
By Lemma~\ref{lem:lw-parity}, $i\ge1$ and $V(L_{i+1})\nsubseteq V(H)$.
Let $L=L_{i+1}$ and use the notation preceding Lemma~\ref{lem:lw-parity}.

By the choice of $H$, there do not exist an even subpath $Q$ of $H$
of length at least four, with ends $a,b$, and a vertex $v\notin V(H)$
such that
\begin{equation}\label{eq:lw-shortcut}
                    \{a,b\}\subseteq N_H(v)\subseteq V(Q).
\end{equation}
Indeed, the other $a$-$b$ path of $H$ has even length at least two
and its interior is anticomplete to $v$. Together with $avb$ it
induces a shorter even hole.

Let $\mathcal P$ be the set of components of $H[V(H)\cap V(L)]$.
Each member of $\mathcal P$ is a path with distinct ends, since the
two neighbors in $H$ of a singleton component $s$ would belong to
the clique $A(s)$. For $sLt\in\mathcal P$, let $x,y$ be the neighbors
in $H$ of $s,t$, respectively, outside $L$. Possibly $x=y$.

\begin{claim}\label{cl:lw-ends}
For every $sLt\in\mathcal P$, there exist $j,k\in[m]$ such that
\[
\begin{array}{lll}
 (s,x)=(s_j^+,u_j) &\text{or}& s=e_j^+,\quad x\in A_j,\\
 (t,y)=(s_{k-1}^-,u_k) &\text{or}& t=e_k^-,\quad y\in A_k.
\end{array}
\]
\end{claim}
\begin{claimproof}
If $x\in V(L_i)$, let $j$ be such that $x=u_j$. Otherwise, by R1
and R2, $s\in R(u_j)$ and $x\in A_j$ for some $j\in[m]$. In either
case $s\in N_{Y_j}(x)$. We show that $s$ is the last neighbor of $x$
on $Y_j$.

Suppose not, and let $s'$ be the next such neighbor. No internal
vertex of $sLt$ is adjacent to $x$. If $s'=t$, then $x=y$ and
$|V(H)|=\ell(sLt)+2$ is odd by Lemma~\ref{lem:lw-parity}\textup{(i)},
a contradiction. Thus $t$ is internal to $sLs'$ and $xt\notin E(G)$.
Since $t$ has a neighbor in $V_i$, we have $t\in R(u_j)$. Indeed,
if $x\in A_j$ then $s,s'\in R(u_j)$, and if $x=u_j$ then all four
vertices $s_{j-1}^\pm,s_j^\pm$ are adjacent to $x$.

It follows from~\eqref{eq:lw-containment} that $y\in C_j$.
Since $x\ne y$ and $C_j$ is a clique, $xy\in E(G)$. Hence $H$
is the union of $sLt$ and $tyxs$. In particular,
$N_{sLt}(x)=\{s\}$ and $N_{sLt}(y)=\{t\}$.
By Lemma~\ref{lem:lw-parity}\textup{(ii)}, $|V(H)|=\ell(sLt)+3=5$, a
contradiction. Thus $s$ is the last neighbor of $x$ on $Y_j$,
which gives the first assertion by R1 and R2. The same argument,
taking the preceding neighbor in place of the next, proves the second.
\end{claimproof}

By Claim~\ref{cl:lw-ends}, for every $j\in[m]$ with $u_j\in V(H)$,
\begin{equation}\label{eq:lw-contact}
                N_H(u_j)\cap V(L)\subseteq\{s_{j-1}^-,s_j^+\}.
\end{equation}

\begin{claim}\label{cl:lw-whole}
For every $j\in[m]$, $V(T_j)\nsubseteq V(H)$.
\end{claim}
\begin{claimproof}
Suppose that $V(T_j)\subseteq V(H)$. Every term of $R(u_j)$ is
internal to $T_j$, and so has no neighbor in $V(H)\setminus V(L)$.
It follows from~\eqref{eq:lw-containment} that $C_j\cap V(H)=\varnothing$.
Let
\[
 a=\left\{\begin{array}{ll}
 u_{j-1} &\text{if }u_{j-1}\in V(H),\\
 s_{j-1}^- &\text{otherwise},
 \end{array}\right.\qquad
 b=\left\{\begin{array}{ll}
 u_{j+1} &\text{if }u_{j+1}\in V(H),\\
 s_j^+ &\text{otherwise}.
 \end{array}\right.
\]
If $u_{j-1}\in V(H)$, then $as_{j-1}^+\in E(H)$ and
$s_{j-1}^-\notin V(H)$ by~\eqref{eq:lw-contact}. Otherwise
$s_{j-1}^+$ has no neighbor in $V(H)\setminus V(L)$. Since the two
internal vertices of $s_{j-1}^-Ls_{j-1}^+$ have no neighbors in $V_i$,
this entire path belongs to $H$. Thus $T_j$ extends in $H$ at its
first end to $a$ by a path of length one or three. Likewise it
extends at its last end to $b$ by a path of length one or three.

Let $Q$ be the resulting $a$-$b$ path in $H$. By
Lemma~\ref{lem:lw-parity}\textup{(iii)}, $Q$ has even length at
least four. Since $C_j\cap V(H)=\varnothing$ and
$N_L(u_j)\subseteq V(Y_j)$, the two extensions give
$\{a,b\}\subseteq N_H(u_j)\subseteq V(Q)$, contrary
to~\eqref{eq:lw-shortcut}.
\end{claimproof}

For $j\in[m]$ with $A_j\ne\varnothing$, let
\[
         T_j^-=s_{j-1}^+Le_j^-,\qquad T_j^+=e_j^+Ls_j^-.
\]
By Lemma~\ref{lem:lw-parity}\textup{(iii)}, both paths have length two.
We claim that
\begin{equation}\label{eq:lw-components}
     \mathcal P\subseteq\bigcup_{j\in[m]:\,A_j\ne\varnothing}
                                 \{T_j^-,T_j^+\}.
\end{equation}
Let $sLt\in\mathcal P$. If $s=s_{j-1}^+$, then $t$ precedes $s_j^-$
on $T_j$ by Claim~\ref{cl:lw-whole}. By Claim~\ref{cl:lw-ends},
$t=e_j^-$ and $A_j\ne\varnothing$. Otherwise $s=e_j^+$ and
$A_j\ne\varnothing$ for some $j$. By Claim~\ref{cl:lw-whole},
$sLt$ does not contain $T_{j+1}$. Thus by Claim~\ref{cl:lw-ends},
either $t=s_j^-$, or $t=e_{j+1}^-$ and $A_{j+1}\ne\varnothing$.
The latter is impossible by~\eqref{eq:lw-adjacent}.
This proves~\eqref{eq:lw-components}.

Fix $j$ such that $T_j^-\in\mathcal P$ or $T_j^+\in\mathcal P$.
By R1, R2 and Claim~\ref{cl:lw-ends}, $u_j\notin V(H)$ and
$A_j\cap V(H)=\{z\}$ for some $z$. Let $x^-=u_{j-1}$ and $x^+=u_{j+1}$.
For each $\varepsilon\in\{-,+\}$ we have
\[
                 T_j^\varepsilon\in\mathcal P
                 \quad\Longleftrightarrow\quad x^\varepsilon\in V(H).
\]
The forward implication follows from Claim~\ref{cl:lw-ends}.
For the converse, suppose that $x^+\in V(H)$.
By~\eqref{eq:lw-adjacent} and~\eqref{eq:lw-contact},
\[
                N_H(x^+)\subseteq\{s_j^-,u_{j+2},s_{j+1}^+\}.
\]
Since $u_{j+2}s_{j+1}^+\in E(G)$ and the two neighbors of $x^+$
in $H$ are nonadjacent, we have $s_j^-\in V(H)$.
By~\eqref{eq:lw-components}, $T_j^+\in\mathcal P$.
For $x^-\in V(H)$ the same argument applies, since $u_{j-2}s_{j-2}^-\in E(G)$ and
$N_H(x^-)\subseteq\{s_{j-1}^+,u_{j-2},s_{j-2}^-\}$.

Extend each of $T_j^-,T_j^+$ belonging to $\mathcal P$ by the two
edges of $H$ leaving it. For each such $T_j^\varepsilon$, this gives a $z$-$x^\varepsilon$
path of length four. The union $Q$ of these paths is a
subpath of $H$ of length four or eight. Both ends of $Q$ are adjacent
to $u_j$. By~\eqref{eq:lw-adjacent} and~\eqref{eq:lw-components},
$s_{j-1}^-,s_j^+\notin V(H)$ and no term of $R(u_j)$ in $H$ is
adjacent to $u_j$. Hence
\[
 N_H(u_j)\subseteq
 \{x^-,x^+,z,s_{j-1}^+,s_j^-\}\cap V(H)\subseteq V(Q),
\]
contrary to~\eqref{eq:lw-shortcut}. This completes the proof.
\end{proof}

\subsection{A tree decomposition}\label{subsec:lw-tree}
Our goal is to construct a tree decomposition of each induced
subgraph $G[X]$ of $G=\cE_n(f)$ in which every bag is contained in
the union of at most three sets of the form
$X\cap(V(Z)\cup A(w_Z))$. Here $Z$ is a path in an auxiliary plane
graph $D(G)$ meeting each layer at most once, and $w_Z$ is its
vertex of least layer index. We will partition $V(D(G))$ into such
paths and obtain an outerplanar graph by contracting each of them
to a vertex.

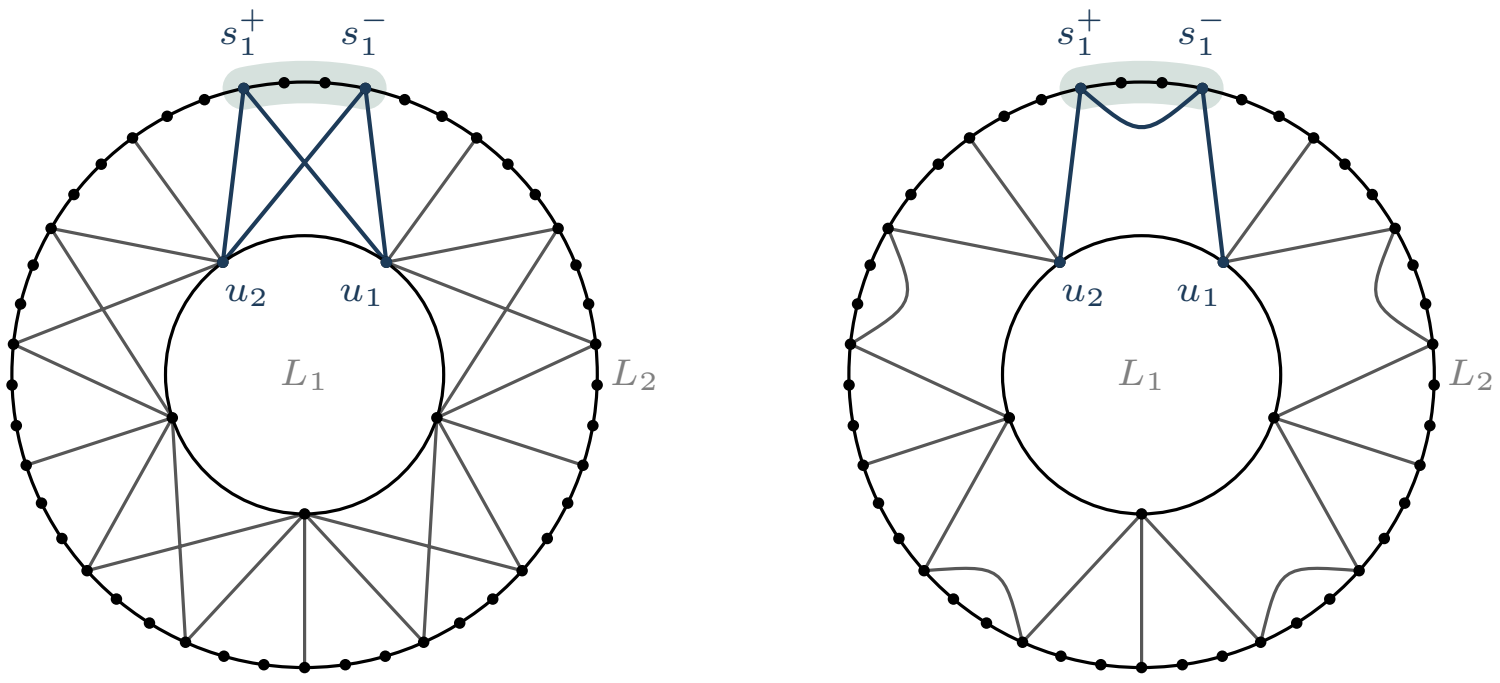
\begin{figure}[t]
\centering
\begin{tikzpicture}[manuscript graph,
  chosen/.style={draw=graphblue,line width=.78pt},
  auxiliary/.style={draw=black!66}, scale=0.8]
  \foreach \side/\dx in {0/0,1/6.92}{
    \begin{scope}[shift={(\dx,0)}]
      \foreach \i in {0,...,4}
        \coordinate (u\i) at ({54+72*\i}:1.15);
      \foreach \j in {0,...,44}
        \coordinate (v\j) at ({54+8*\j}:2.42);
      \draw[graph band=graphgreen] (v3) arc (78:102:2.42);
      \foreach \i in {0,...,4}{
        \pgfmathtruncatemacro{\nextu}{mod(\i+1,5)}
        \pgfmathtruncatemacro{\firstv}{9*\i}
        \pgfmathtruncatemacro{\minusv}{9*\i+3}
        \pgfmathtruncatemacro{\plusv}{9*\i+6}
        \draw[auxiliary] (u\i)--(v\firstv);
        \ifnum\i=0\relax
          \tikzset{local edge/.style={chosen}}
        \else
          \tikzset{local edge/.style={auxiliary}}
        \fi
        \ifnum\side=0\relax
          \draw[local edge] (u\i)--(v\minusv)--(u\nextu)
                             (u\i)--(v\plusv)--(u\nextu);
        \else
          \draw[local edge] (u\i)--(v\minusv)
            .. controls ({90+72*\i}:1.94) .. (v\plusv)--(u\nextu);
        \fi
      }
      \draw (0,0) circle[radius=1.15] (0,0) circle[radius=2.42];
      \foreach \i in {0,...,4} \node[graph vertex] at (u\i) {};
      \foreach \j in {0,...,44} \node[graph vertex] at (v\j) {};
      \foreach \a in {u0,u1,v3,v6} \node[graph vertex,fill=graphblue] at (\a) {};
      \node[text=graphblue] at (54:.81) {$u_1$};
      \node[text=graphblue] at (126:.81) {$u_2$};
      \node[above=2pt,text=graphblue] at (v3) {$s_1^-$};
      \node[above=2pt,text=graphblue] at (v6) {$s_1^+$};
      \node[graph label] at (0,0) {$L_1$};
      \node[graph label] at (2.73,0) {$L_2$};
    \end{scope}
  }
\end{tikzpicture}
\caption{The graphs $G=\cE_2(f)$ (left) and $D(G)$ (right).
The arc $s_1^-L_2s_1^+$ is green in both drawings.}
\label{fig:lw-disc}
\end{figure}

For $1\le i<n$, write $L_i=u_1\cdots u_mu_1$ as in the construction,
with subscripts taken modulo $m$, and let
\[
 M_i=\{uv:u\in V(L_i),\ v\in R(u)\}
      \cup\bigcup_{j=1}^m\{u_js_j^-,\ s_j^-s_j^+,\ s_j^+u_{j+1}\}.
\]
Let $D(G)$ be the graph with vertex set $V(G)$ and edge set
\[
              E(D(G))=\bigcup_{i=1}^n E(L_i)\ \cup\
                         \bigcup_{i=1}^{n-1}M_i.
\]
Thus, for $1\le i<n$ and $j\in[m]$, the four spokes of R2 at
$u_ju_{j+1}$ are replaced by the three edges of the path
$u_js_j^-s_j^+u_{j+1}$ (see Figure~\ref{fig:lw-disc}).
In particular, $s_j^-s_j^+\in E(D(G))\setminus E(G)$, since
$\ell(s_j^-L_{i+1}s_j^+)=3$ by R2 and R3.

Draw $L_1,\ldots,L_n$ on concentric circles in their given cyclic
orders, with $L_1$ innermost and $L_n$ outermost. For $1\le i<n$,
the neighbors of $u_j$ on $L_{i+1}$ in $D(G)$ occur in the order
\[
                      s_{j-1}^+,\ R(u_j),\ s_j^-.
\]
By R3 these lists are disjoint and occur in the cyclic order of
$u_1,\ldots,u_m$. Thus the edges between $L_i$ and $L_{i+1}$ can be
drawn in the annulus between the two circles without crossings.
For every $j\in[m]$, neither internal vertex of $s_j^-L_{i+1}s_j^+$
has a neighbor in $L_i$ in $D(G)$. We may therefore draw $s_j^-s_j^+$
along this arc in the same annulus. This gives a plane drawing of
$D(G)$ with outer face bounded by $L_n$.

For every $x\in V(G)$, let
\[
           D_x=D(G)\big[\{v\in V(G):x\in C(v)\}\big].
\]
We claim that $D_x$ is connected. Indeed, $x\in V(D_x)$.
Let $v\in V(D_x)\setminus\{x\}$, say $v\in V(L_{i+1})$.
Then $x\in A(v)$. If $v\in R(u)$ for some $u\in V(L_i)$,
then $x\in C(u)$ by~\eqref{eq:lw-containment}, and so $vu\in E(D_x)$.
Otherwise $v\in\{s_j^-,s_j^+\}$ and $x\in\{u_j,u_{j+1}\}$ for
some $j$. By R2, the $v$-$x$ subpath of $u_js_j^-s_j^+u_{j+1}$
lies in $D_x$. In either case $v$ has a path in $D_x$ to a vertex
of $L_i$. It follows by induction on the layer index that $v$ has
a path to $x$ in $D_x$, as claimed.

For every $u\in V_{n-1}$, choose $p(u)\in R(u)$. Let $F$ be the
spanning subgraph of $D(G)$ with edge set
$\{up(u):u\in V_{n-1}\}$. Since the tuples $R(u)$ are pairwise
disjoint, every component $Z$ of $F$ is a path meeting each layer
from its first layer to $L_n$ exactly once. Let $w_Z$ be its first
vertex and let
\begin{equation}\label{eq:lw-bz}
               B_Z=\bigcup_{u\in V(Z)}C(u)=V(Z)\cup A(w_Z).
\end{equation}
The equality follows by induction along $Z$, since
$C(p(u))\subseteq C(u)\cup\{p(u)\}$ by~\eqref{eq:lw-containment}.

\begin{lemma}\label{lem:lw-tree}
For every choice of $p$ and every $X\subseteq V(G)$, $G[X]$ has a
tree decomposition each of whose bags is contained in the union of
at most three sets $B_Z\cap X$, where $Z$ is a component of $F$.
\end{lemma}
\begin{proof}
Let $K$ be obtained from $D(G)$ by contracting each component $Z$ of
$F$ to a vertex, also denoted by $Z$, and let $\rho:V(D(G))\to V(K)$
be the contraction map. The graph $K$ is outerplanar. Indeed, add a
vertex in the outer face of $D(G)$ adjacent to every vertex of $L_n$.
Since each component of $F$ meets $L_n$, after the contractions
the added vertex is universal. Deleting it leaves all vertices of
$K$ incident with one face.

Let $(T,\beta)$ be a tree decomposition of $K$ of width at most two.
For $t\in V(T)$ let
\[
                     \beta'(t)=X\cap\bigcup_{Z\in\beta(t)}B_Z.
\]
For every $x\in X$, the set $\{Z:x\in B_Z\}=\rho(V(D_x))$ is nonempty
and connected in $K$. Thus the nodes $t$ with $x\in\beta'(t)$ induce
a nonempty subtree of $T$, since the subtrees corresponding to adjacent
vertices of $K$ intersect.

Let $xy\in E(G[X])$. If $xy$ is a layer edge, then $xy\in E(D(G))$,
so $\rho(x),\rho(y)$ are equal or adjacent in $K$. Hence some bag
of $(T,\beta)$ contains both. If $xy$ is a spoke, say $x\in A(y)$,
then $\{x,y\}\subseteq C(y)\subseteq B_{\rho(y)}$. In either case
$\{x,y\}\subseteq\beta'(t)$ for some $t\in V(T)$. This proves that
$(T,\beta')$ is the required tree decomposition.
\end{proof}

\subsection{Separating two connected sets}\label{subsec:lw-separation}
We shall use the two common neighbors in R2 to follow a separator
through consecutive layers.

\begin{lemma}\label{lem:lw-lower}
There exists $\zeta_{\ref{lem:lw-lower}}\in\mathbb N$ such that for every
$n\ge1$ and $G=\cE_n(f_*)$,
$\log(n+1)\le\zeta_{\ref{lem:lw-lower}}\,\ta(G).$
\end{lemma}
\begin{proof}
Let $(T,\beta)$ be a tree decomposition of $G$ with
$r=\max_{t\in V(T)}\alpha(\beta(t))=\ta(G)$ and let $h=r+1$.
We may assume that $h\le n$, since otherwise $\log(n+1)\le n\le r$.

By R1--R3, $|V(L_{i+1})|\ge2|V(L_i)|$ for $i<n$. Since
$|V(L_1)|=5$, $L_h$ has a stable set $\{x_{1,h},\ldots,x_{h,h}\}$.
For every $j\in[h]$ and $h\le i<n$, choose $x_{j,i+1}\in R(x_{j,i})$
adjacent to $x_{j,i}$, using~\eqref{eq:lw-containment}. Let
\[
                       X_j=\{x_{j,i}:h\le i\le n\}\qquad(j\in[h]).
\]
Then $X_1,\ldots,X_h$ are connected and pairwise anticomplete.
Indeed, for each $i>h$ the vertices $x_{1,i},\ldots,x_{h,i}$ are
distinct and pairwise nonadjacent by R1 and R3. Moreover,
by~\eqref{eq:lw-containment} and induction on $i$,
\[
 A(x_{j,i})\setminus V_{h-1}\subseteq\{x_{j,k}:h\le k<i\}
                         \qquad(j\in[h],\ h\le i\le n).
\]

For each $j\in[h]$, let $T^j$ be the subtree of $T$ induced by the
nodes whose bags meet $X_j$. Since $h>r$, no bag meets every $X_j$.
By the Helly property, two of these subtrees, say $T^1,T^2$, are
disjoint. Choose an edge $tt'$ of $T$ such that $T^1,T^2$ lie in
different components of $T-tt'$. Then $S=\beta(t)\cap\beta(t')$
is disjoint from $X_1\cup X_2$ and separates $X_1$ from $X_2$ in $G$.
Indeed, the subtree of each vertex outside $S$ lies in one component
of $T-tt'$, and adjacent vertices outside $S$ have intersecting
subtrees. In particular,
\begin{equation}\label{eq:lw-separate}
 V(L_i)\setminus S\text{ meets at least two components of }G-S
                         \qquad(h\le i\le n).
\end{equation}

Starting with $S$, repeatedly choose a remaining vertex $v$ of maximum
layer index and delete all remaining vertices of $C(v)$, until none
remain. Let $U$ be the set of chosen vertices. Two vertices of $U$
in different layers are nonadjacent, since the one in the later layer
was chosen first. As each layer is $3$-colorable,
\begin{equation}\label{eq:lw-chosen}
           S\subseteq\bigcup_{v\in U}C(v),\qquad
           |U|\le3\alpha(S)\le3r.
\end{equation}

For $x\in R(u)$ call $u$ the \emph{predecessor} of $x$. All other
vertices have no predecessor. From each $v\in U$ follow predecessors
until reaching a vertex with no predecessor. Let $F'$ be the union of the
resulting paths in $D(G)$, with edges
directed from predecessor to child. Then $F'$ is a rooted forest, since
each vertex has at most one predecessor and each edge goes from one
layer to the next.
For $v\in U$ with root $w$, let $wF'v$ be the path from $w$ to $v$.
By~\eqref{eq:lw-containment},
\begin{equation}\label{eq:lw-trace}
                     C(v)\subseteq V(wF'v)\cup A(w).
\end{equation}
Here $A(w)$ is empty unless $w$ was obtained by R2, in which case
it consists of two vertices in the layer preceding $w$.

Let $M\subseteq[n]$ consist of the indices of the layers containing
a vertex of $U$, a root of $F'$ or a vertex with at least two children
in $F'$. Also include the index of the layer preceding each root
obtained by R2. Every leaf of $F'$ belongs to $U$. In each rooted
tree the number of vertices with at least two children is at most
the number of leaves minus one. Hence $|M|\le3|U|$.

\begin{claim}\label{cl:lw-gap}
Let $h\le a\le b\le n$ with $\{a,\ldots,b\}\cap M=\varnothing$.
Then $b<4a$.
\end{claim}
\begin{claimproof}
For every $i\in\{a,\ldots,b\}$, by~\eqref{eq:lw-chosen},
\eqref{eq:lw-trace} and the choice of $M$,
\[
                         S\cap V(L_i)\subseteq V(F').
\]
Every vertex of $F'$ on these layers has a predecessor and exactly
one child in $F'$. In particular, $S\cap V(L_i)$ is stable by R3.

We show by induction that there exist $v_i\in S\cap V(L_i)$ for
$a\le i\le b$ such that $v_{i+1}$ is the child of $v_i$ in $F'$
for $i<b$, and the two layer neighbors of each $v_i$ belong to
distinct components of $G-S$. For $i=a$, by~\eqref{eq:lw-separate},
two consecutive vertices in the cyclic order of $V(L_a)\setminus S$
belong to distinct components of $G-S$. They are nonadjacent, and
since $S\cap V(L_a)$ is stable, the open arc between these consecutive
vertices contains exactly one vertex $v_a$ of $S$.

Suppose that $a\le i<b$ and $v_i$ has been chosen. Write
$L_i=u_1\cdots u_mu_1$ with $v_i=u_j$. In $L_{i+1}$ consider
\[
                         T_j=s_{j-1}^+L_{i+1}s_j^-.
\]
Its ends have no predecessor, so neither belongs to $S$, since $i+1\notin M$. By R2,
$s_{j-1}^+$ is adjacent to $u_{j-1}$ and $s_j^-$ to $u_{j+1}$.
Thus the ends of $T_j$ belong to distinct components of $G-S$.
Consequently $V(T_j)\cap S\ne\varnothing$. Every vertex of this
intersection has a predecessor, necessarily $v_i$. Since $v_i$ has
a unique child $v_{i+1}$ in $F'$, we have
$V(T_j)\cap S=\{v_{i+1}\}$. The two components of $T_j-v_{i+1}$
contain the two ends of $T_j$, respectively. Thus the layer neighbors of
$v_{i+1}$ belong to distinct components of $G-S$. This proves the inductive
step.

For each $a\le i<b$, choose $v\in U$ with $v_i\in C(v)$.
By~\eqref{eq:lw-trace} and since $i\notin M$, the path from the
root of $v$ to $v$ contains $v_i$. Since no layer from $L_i$ to
$L_b$ meets $U$ or contains a vertex with at least two children in $F'$,
this path contains $v_i,\ldots,v_b$ in order. Applying
\eqref{eq:lw-containment} backwards from $v$ to $v_b$ gives
$v_i\in C(v_b)$. Indeed, at each step $v_i$ is in a strictly earlier
layer than the vertex whose predecessor we take. Thus
\[
                         b-a+1\le |C(v_b)|\le\eta_b.
\]
If $b\ge4a$, then $a\ge h\ge2$ gives $\eta_b=f_*(b)
=b-\lfloor b/4\rfloor\le b-a$, a contradiction.
\end{claimproof}

Let $d=1+\lfloor\log_4 n\rfloor$. There are $d$ powers of four
in $[n]$. By Claim~\ref{cl:lw-gap}, every maximal interval in
$\{h,\ldots,n\}\setminus M$ contains at most one of them.
There are at most $|M|+1$ such intervals. Since $|M|\le3|U|$,
it follows from~\eqref{eq:lw-chosen} that
\[
             \log(n+1)\le2d\le2\big((h-1)+|M|+(|M|+1)\big)
             \le\zeta_{\ref{lem:lw-lower}}\,r
\]
for an absolute constant $\zeta_{\ref{lem:lw-lower}}$, as required.
\end{proof}

\subsection{Proof of Theorem~\ref{thm:lw}}\label{subsec:lw-proof}

\begin{proof}\claimsfor{thm:lw}%
By Lemma~\ref{lem:lw-even}, $G$ is even-hole-free.
We use the notation of Section~\ref{subsec:lw-tree}. Let
$\varnothing\ne X\subseteq V(G)$, $H=G[X]$ and $q=\omega(H)$.
For every full vertex $u\in V_{n-1}$, let
\[
 z(u)=\left\{\begin{array}{ll}
 \min(C(u)\setminus X)&\text{if }C(u)\nsubseteq X,\\
 \min C(u)&\text{if }C(u)\subseteq X,
 \end{array}\right.
\]
where the minima are taken in the order of the construction.
For every $u\in V_{n-1}$, choose $p(u)\in R(u)$ such that
\begin{equation}\label{eq:lw-choice}
 A(p(u))=\left\{\begin{array}{ll}
 C(u)&\text{if }u\text{ is not full},\\
 C(u)\setminus\{z(u)\}&\text{if }u\text{ is full}.
 \end{array}\right.
\end{equation}
This is possible by R1. Let $F$ be the resulting spanning forest of
$D(G)$.

\begin{claim}\label{cl:lw-size}
For every component $Z$ of $F$,
\[
              |B_Z\cap X|\le q+|\{i:1\le i<n,\ \eta_{i+1}\le q\}|.
\]
\end{claim}
\begin{claimproof}
Let $v$ be the last vertex of $Z$. For each $x\in B_Z\cap X$, let
$u$ be the last vertex of $Z$ with $x\in C(u)$. If $u=v$, then
$x\in C(v)\cap X$, a clique of $H$. Otherwise $x\notin A(p(u))$.
By~\eqref{eq:lw-choice}, $u$ is full, $x=z(u)$ and $C(u)\subseteq X$.
Thus, if $u\in V(L_i)$, we have $\eta_{i+1}=|C(u)|\le q$.
Since $Z$ meets $L_i$ at most once and $u$ determines $x$, the
assertion follows.
\end{claimproof}

\emph{Proof of \textup{(i)}.} Suppose that $f=f_*$. Since $\eta_{i+1}\ge3(i+1)/4$,
Claim~\ref{cl:lw-size} and Lemma~\ref{lem:lw-tree} give
\[
                 \tw(H)+1\le 3\bigl(q+4q/3\bigr).
\]
For the remainder of \textup{(i)}, take $X=V(G)$ and let $F$ be the forest
given by~\eqref{eq:lw-choice}.
In particular, $z(u)=\min C(u)$ for every full $u$.

\begin{claim}\label{cl:lw-recent}
Let $Z$ be a component of $F$ and let $v_i,v_j$ be the vertices of
$Z$ on $L_i,L_j$, respectively. If $i<j<4i$, then $v_iv_j\in E(G)$.
\end{claim}
\begin{claimproof}
Fix $i$ and suppose that $j$ is minimum with $i<j<4i$ and
$v_iv_j\notin E(G)$. Then $v_i\in C(v_{j-1})$, where $v_{j-1}$ is
the vertex of $Z$ on $L_{j-1}$. Since $v_j=p(v_{j-1})$, it follows
from~\eqref{eq:lw-choice} that $v_{j-1}$ is full and
$v_i=\min C(v_{j-1})$. By~\eqref{eq:lw-bz}, every vertex of
$C(v_{j-1})$ outside $Z$ precedes $v_i$. Consequently
\[
 C(v_{j-1})\subseteq V(Z)\cap\bigcup_{k=i}^{j-1}V(L_k),\qquad
 j-\lfloor j/4\rfloor\le\eta_j=|C(v_{j-1})|\le j-i,
\]
contrary to $j<4i$.
\end{claimproof}

Let $Z$ be a component of $F$ and let $d=1+\lfloor\log_4 n\rfloor$. By
Claim~\ref{cl:lw-recent}, for
each $0\le j<d$, the vertices of $Z$ on layers of index $i$ with
$4^j\le i<4^{j+1}$ form a clique. Since $A(w_Z)$ is also a clique,
by~\eqref{eq:lw-bz} we have $\alpha(B_Z)\le d+1$.
By Lemmas~\ref{lem:lw-tree} and~\ref{lem:lw-lower},
\[
          \frac{\log(n+1)}{\zeta_{\ref{lem:lw-lower}}}
               \le\ta(G)\le 3(d+1).
\]
This proves \textup{(i)} for a sufficiently large absolute constant.

\emph{Proof of \textup{(ii)}.} Suppose that $f=f_4$. Then $\eta_i=4$ for every $i\in[n]$.
Recall that $\tw(G)\ge n-1$. Let $K$ be a clique of size at least
three in $G$ and let $i$ be maximum with $K\cap V(L_i)\ne\varnothing$.
Since $L_i$ is a hole, $K$ meets an earlier layer. By R3, no edge of
$L_i$ has both ends adjacent to a vertex in an earlier layer.
Thus $K\cap V(L_i)=\{u\}$ for some $u$ and $K\subseteq C(u)$.
Hence $\omega(G)\le4$.

Let $H=G[X]$ be a nonempty $K_4$-free induced subgraph of $G$ and let
$q=\omega(H)$. Since $q<4$, by Claim~\ref{cl:lw-size},
$|B_Z\cap X|\le q$ for every component $Z$ of the forest obtained
from~\eqref{eq:lw-choice} for this $X$. By Lemma~\ref{lem:lw-tree},
$\tw(H)+1\le3q$. Taking $c_{\ref{thm:lw}}$ large enough for both
\textup{(i)} and \textup{(ii)} completes the proof.
\end{proof}

Let $\mathcal C_*$ be the hereditary closure of
$\{\cE_n(f_*):n\ge1\}$. By Theorem~\ref{thm:lw}\textup{(i)},
$\tw(H)\le c_{\ref{thm:lw}}\,\omega(H)$ for every $H\in\mathcal C_*$,
whereas $\ta$ is unbounded on $\mathcal C_*$. This answers
Question~1.6 of Chudnovsky and Trotignon~\cite{ct} in the negative.

Fix an integer $t>\max\{3,c_{\ref{thm:lw}}\}$. By
Theorem~\ref{thm:lw}\textup{(ii)}, the even-hole-free graphs
$\cE_n(f_4)$ have unbounded treewidth, whereas every complete or
$K_4$-free induced subgraph has treewidth less than $t$.
This refutes Conjecture~1.13 of Hajebi~\cite{HajebiEHF}.

%\section{Bipartite induced minors}\label{sec:lw-applications}

\subsection{Bipartite induced minors}\label{subsec:lw-planar}
Recently, the authors of~\cite{CHKTW}, raised the following
question:

\begin{question}[Chudnovsky, Hatzel, Korhonen,
Trotignon and Wiederrecht~\cite{CHKTW}]
Does any even-hole-free layered wheel of Sintiari and
Trotignon~\cite[Construction~3.6]{st} contain $K_{3,3}$
as an induced minor?
\end{question}

The wheels in this question have paths as layers. For the variant
with cyclic layers in Section~\ref{sec:lw}, we prove the following.

\begin{theorem}\label{thm:lw-planar}
For every slow function $f$ and every $n\ge1$, every bipartite induced
minor of $\cE_n(f)$ is planar.
\end{theorem}

\begin{proof}
Let $G=\cE_n(f)$ and let $G^+=\cE_{n+1}(f)$ be obtained from $G$ by
adding one layer. Draw $D(G^+)$ as in Section~\ref{subsec:lw-tree} in
a closed disc $\Delta$ with $L_{n+1}$ on its boundary.
For $x\in V(G)$ let
\[
           D_x=D(G^+)\big[\{v\in V(G^+):x\in C(v)\}\big].
\]
Recall that $D_x$ is connected. We first show that for all distinct
$x,y\in V(G)$,
\begin{equation}\label{eq:lw-boundary}
 xy\in E(G)
 \quad\Longleftrightarrow\quad
 V(D_x)\cap V(D_y)\cap V(L_{n+1})\ne\varnothing.
\end{equation}
Indeed, if $xy\notin E(G)$, then $D_x$ and $D_y$ are disjoint,
since $C(v)$ is a clique for every $v\in V(G^+)$. Conversely,
suppose that $xy\in E(G)$. If $xy$ is a spoke, say $x\in A(y)$,
then $\{x,y\}\subseteq C(y)$. If $xy$ is a layer edge, then
$\{x,y\}\subseteq C(z)$ for either common neighbor $z$ of $x,y$
obtained by R2 in the next layer. Thus we may choose $i$ maximum
such that $\{x,y\}\subseteq C(v)$ for some $v\in V(L_i)$. Fix such a $v$.

Suppose that $i\le n$. If $v$ is not full, R1 gives $w\in R(v)$
with $A(w)=C(v)$. Otherwise, since $|C(v)|=\eta_{i+1}\ge4$, we may
choose $z\in C(v)\setminus\{x,y\}$ and, by R1, take $w\in R(v)$
with $A(w)=C(v)\setminus\{z\}$. In either case $w\in V(L_{i+1})$
and $\{x,y\}\subseteq C(w)$, contrary to the maximality of $i$.
This proves~\eqref{eq:lw-boundary}.

Let $J$ be a bipartite induced minor of $G$ with bipartition $(U,W)$,
and let $(B_v:v\in V(J))$ be an induced minor model of $J$ in $G$.
For every $v\in V(J)$, let
\[
                         D(v)=\bigcup_{x\in B_v}D_x.
\]
By~\eqref{eq:lw-boundary}, $D_x$ and $D_y$ intersect whenever
$xy\in E(G[B_v])$. Since $G[B_v]$ and each $D_x$ are connected,
so is $D(v)$. For distinct nonadjacent $v,v'\in V(J)$, the sets
$B_v,B_{v'}$ are anticomplete in $G$, and so $D(v)$ and $D(v')$
are disjoint. In particular, the members of each of the two families
$(D(u):u\in U)$ and $(D(w):w\in W)$ are pairwise disjoint.

For each $e=uw\in E(J)$ with $u\in U$ and $w\in W$, choose
\[
              p_e\in V(D(u))\cap V(D(w))\cap V(L_{n+1}).
\]
This is possible by~\eqref{eq:lw-boundary} applied to an edge of $G$
between $B_u$ and $B_w$. The vertices $p_e$ are distinct, since
each vertex of $D(G^+)$ belongs to at most one $D(u)$ with $u\in U$
and at most one $D(w)$ with $w\in W$.

For each $v\in V(J)$, choose a tree $T_v\subseteq D(v)$ containing
$p_e$ for every edge $e$ incident with $v$. If $v$ is isolated, take
$T_v$ to consist of a single vertex of $D(v)$. In the left drawing
of Figure~\ref{fig:lw-planar}, the trees for $U$ and $W$ are blue and
green, respectively, with shared edges in black and some vertices
of degree two suppressed.

\begin{figure}[t]
\centering
\begin{tikzpicture}[manuscript graph,scale=.965,
  disc/.style={draw=black!48,line width=.48pt},
  contact/.style={graph vertex,fill=black},
  witness/.style={circle,draw=black,fill=white,inner sep=0pt,
    outer sep=0pt,minimum size=5.1pt,line width=.55pt},
  branch/.style={graph vertex,fill=#1,minimum size=2.9pt},
  trace/.style={draw=#1,line width=.76pt},
  proof arrow/.style={->,>=stealth,draw=black!62,line width=.7pt}, scale=0.8]

  \foreach \panel/\dx/\rad/\hubrad in {0/0/2.16/1.10,1/5.64/1.47/.70}{
    \begin{scope}[shift={(\dx,0)}]
      \coordinate (hub) at (0,0);
      \ifnum\panel=1\relax
       
        \fill[black!6,even odd rule] (0,0) circle[radius=2.03]
                                  (0,0) circle[radius=\rad];
        \draw[disc] (0,0) circle[radius=2.03];
      \fi
      \draw[disc] (0,0) circle[radius=\rad];
      \foreach \i in {1,...,5}{
        \pgfmathsetmacro{\ang}{90+72*(\i-1)}
        \coordinate (x\i) at (\ang:\hubrad);
        \coordinate (p\i) at (\ang:\rad);
        \coordinate (l\i) at ({\ang-19}:\rad);
        \coordinate (r\i) at ({\ang+19}:\rad);
        \coordinate (q\i) at (\ang:2.03);
        \coordinate (b\i) at ({\ang-19}:2.03);
        \coordinate (c\i) at ({\ang+19}:2.03);
        \coordinate (y\i) at (\ang:2.61);
      }
      
      \def\hubtree{(x3)--(x2)--(hub)--(x5)--(x4) (hub)--(x1)}
      \draw[graph band=graphblue,line width=6.5pt] \hubtree;
      \draw[trace=graphblue] \hubtree;
      \foreach \i in {1,...,5}{
        \pgfmathsetmacro{\ang}{90+72*(\i-1)}
        \pgfmathtruncatemacro{\j}{1+mod(\i,5)}
       
        \def\gaparc{(r\i) .. controls ({\ang+22}:{.69*\rad})
                        and ({\ang+50}:{.69*\rad}) .. (l\j)}
        \draw[graph band=graphblue,line width=6.5pt] \gaparc;
        \draw[trace=graphblue] \gaparc
          node[pos=.30,graph vertex,fill=graphblue] {}
          node[pos=.70,graph vertex,fill=graphblue] {};
        \ifnum\panel=0\relax
          
          \draw[graph band=graphgreen,line width=6.5pt] (l\i)--(x\i)--(r\i);
          \draw[trace=graphgreen] (l\i)--(x\i)--(r\i);
          \begin{scope}[rotate=\ang]
            \fill[graphblue,opacity=.22] (\hubrad,0) rectangle (\rad,.114);
            \fill[graphgreen,opacity=.22] (\hubrad,0) rectangle (\rad,-.114);
            \draw[black,line width=1.02pt] (\hubrad,0)--(\rad,0);
          \end{scope}
          \node[contact] at (x\i) {};
        \else
  
          \draw[graph band=graphblue,line width=6.5pt] (x\i)--(p\i);
          \draw[trace=graphblue] (x\i)--(p\i);
          \def\tripod{(b\i)--(y\i)--(c\i) (y\i)--(q\i)}
          \draw[graph band=graphgreen,line width=6.5pt] \tripod;
          \draw[trace=graphgreen] \tripod;
          \node[graph vertex,fill=graphblue] at (x\i) {};
          \node[branch=graphgreen] at (y\i) {};
          \draw (l\i)--(b\i) (p\i)--(q\i) (r\i)--(c\i);
          \ifnum\i=1\relax
            \draw[line width=1.02pt] (p1)--(q1);
          \fi
          \foreach \z in {b,q,c} \node[contact] at (\z\i) {};
        \fi
        \foreach \z in {l,p,r} \node[contact] at (\z\i) {};
      }
      \node[branch=graphblue] at (hub) {};
      \node[text=graphblue,below=2pt] at (hub) {$D(u)$};
      \node[witness] at (p1) {};
      \node[contact] at (p1) {};
      \ifnum\panel=0\relax
        \node[above=3pt] at (p1) {$p_e$};
        \node[text=graphgreen] at (.60,.89) {$D(w_1)$};
        \node[text=graphblue] at (126:2.69) {$D(u_1)$};
        \node[graph label] at (54:2.61) {$\partial\Delta$};
      \else
        \node[text=graphgreen,above=2pt] at (y1) {$D(w_1)$};
        \node[witness] at (q1) {};
        \node[contact] at (q1) {};
        \node[inner sep=0pt] at (.25,1.75) {$e$};
      \fi
    \end{scope}
  }

  \begin{scope}[shift={(11.16,0)}]
    \coordinate (u) at (0,0);
    \foreach \i in {1,...,5}{
      \pgfmathsetmacro{\ang}{90+72*(\i-1)}
      \coordinate (w\i) at (\ang:1.94);
      \coordinate (u\i) at ({\ang+36}:1.94);
    }
    \foreach \i in {1,...,5}{
      \pgfmathtruncatemacro{\j}{1+mod(\i,5)}
      \draw (u)--(w\i)--(u\i)--(w\j);
    }
    \draw[line width=1.02pt] (u)--(w1);
    \foreach \z/\ink in {u/graphblue,u1/graphblue,u2/graphblue,
      u3/graphblue,u4/graphblue,u5/graphblue,w1/graphgreen,w2/graphgreen,
      w3/graphgreen,w4/graphgreen,w5/graphgreen}{
      \fill[\ink,opacity=.23] (\z) circle[radius=4.5pt];
      \node[branch=\ink] at (\z) {};
    }
    \node[below=3pt,text=graphblue] at (u) {$u$};
    \node[right,inner sep=3pt] at (0,1.04) {$e$};
    \foreach \i in {1,...,5}{
      \pgfmathsetmacro{\ang}{90+72*(\i-1)}
      \node[text=graphgreen] at (\ang:2.34) {$w_{\i}$};
      \node[text=graphblue] at ({\ang+36}:2.34) {$u_{\i}$};
    }
  \end{scope}
  \draw[proof arrow] (2.43,0)--(2.98,0);
  \draw[proof arrow] (8.34,0)--(8.89,0);
\end{tikzpicture}
\caption{From left to right: The disc $\Delta$, the two discs and the annulus, $J$ after contraction.}
\label{fig:lw-planar}
\end{figure}
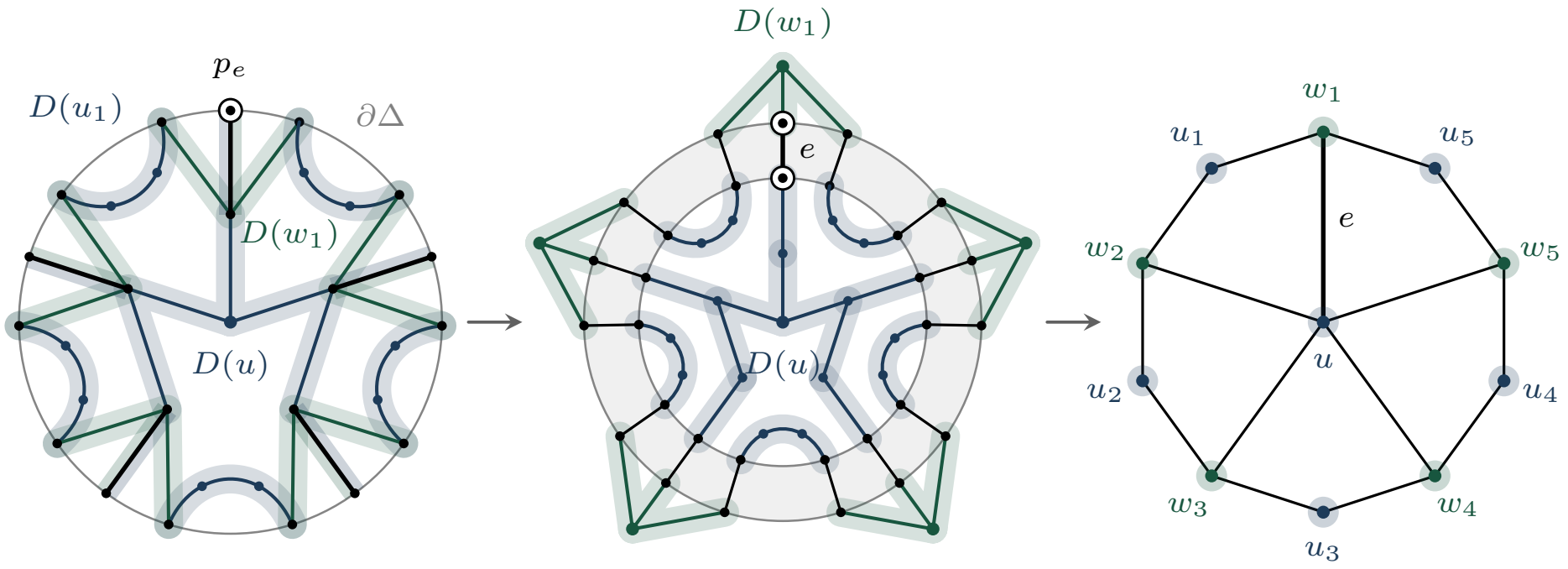

Take two copies $\Delta_U,\Delta_W$ of $\Delta$. Attach them to the
annulus $\partial\Delta\times[0,1]$ by identifying the copies of
each $p\in\partial\Delta$ in $\Delta_U$ and $\Delta_W$ with $(p,0)$
and $(p,1)$, respectively. The resulting surface is a sphere.
In $\Delta_U$ retain only the trees $T_u$ for $u\in U$, and in
$\Delta_W$ only the trees $T_w$ for $w\in W$. For each $e=uw\in E(J)$
with $u\in U$ and $w\in W$, join the two copies of $p_e$ by the arc
$\{p_e\}\times[0,1]$. These arcs are pairwise disjoint, since the
$p_e$ are distinct, and meet the retained trees only at their ends
(see Figure~\ref{fig:lw-planar}, middle, with $\Delta_W$ the exterior disc).

The retained trees are pairwise disjoint. Contracting each $T_v$
to $v$ therefore gives a drawing of $J$ on the sphere, in which
the arc $\{p_e\}\times[0,1]$ becomes the edge $e$. Deleting a point
of the sphere outside the drawing gives a plane drawing of $J$
(see Figure~\ref{fig:lw-planar}, right, where $e=uw_1$).
\end{proof}

\subsection*{Acknowledgment} We are grateful to Maria Chudnovsky and Martin Milanič for helpful feedback and encouragement. The first author also thanks Nicolas Trotignon for early discussions on~\cref{ques:linear-twomega}.

\subsection*{AI disclosure}
All ideas and results in this paper are the product of human authorship.
Claude Opus 5.5, under the programme \emph{Claude Team plan for scientists}, was used to improve the write-up and to check for mistakes.
The authors take full responsibility for the content of the paper.

\bibliographystyle{abbrv}
\bibliography{ref}

@misc{ccfl,
  author       = {Chudnovsky, M. and Codsi, J. and Fischer, D. and Lokshtanov, D.},
  title        = {Induced minors and subpolynomial treewidth},
  year         = {2026},
  howpublished = {Manuscript available at \url{https://arxiv.org/abs/2512.18835v4}},
}

@article{HajebiEHF,
  author       = {Hajebi, S.},
  title        = {Chordal graphs, even-hole-free graphs and sparse obstructions to bounded
                  treewidth},
  journal      = {J. Graph Theory},
  year         = {2025},
  volume       = {110},
  number       = {3},
  pages        = {351--365},
  doi          = {10.1002/jgt.23276},
}

@misc{nikabadi2026inducedII,
  author       = {Nikabadi, A. and Rz{\k{a}}{\.z}ewski, P.},
  title        = {Induced packing treewidth {II}. {Excluding} a clique or a biclique},
  year         = {2026},
  howpublished = {Manuscript available at \url{https://arxiv.org/abs/2609.21615}},
}

@misc{nikabadi2026inducedIII,
  author       = {Nikabadi, A. and Rz{\k{a}}{\.z}ewski, P.},
  title        = {Induced packing treewidth {III}. {Branch} decompositions},
  year         = {2026},
  howpublished = {Manuscript available at \url{https://arxiv.org/abs/2611.12358}},
}

@article{chs,
  author       = {Chudnovsky, M. and Hajebi, S. and Spirkl, S.},
  title        = {Induced subgraphs and tree decompositions {XVI}. {Complete} bipartite induced
                  minors},
  journal      = {J. Combin. Theory Ser. B},
  year         = {2026},
  volume       = {176},
  pages        = {287--318},
  doi          = {10.1016/j.jctb.2025.09.005},
  url          = {https://doi.org/10.1016/j.jctb.2025.09.005},
}

@article{ct,
  author       = {Chudnovsky, M. and Trotignon, N.},
  title        = {On treewidth and maximum cliques},
  journal      = {Innov. Graph Theory},
  year         = {2025},
  volume       = {2},
  pages        = {223--243},
  publisher    = {Stichting Innovations in Graph Theory},
  doi          = {10.5802/igt.11},
  language     = {en},
  url          = {https://igt.centre-mersenne.org/articles/10.5802/igt.11/},
}

@misc{nikabadi,
  author       = {Nikabadi, A.},
  title        = {On (pathwidth, clique)-boundedness},
  year         = {2026},
  howpublished = {Manuscript available at \url{https://arxiv.org/abs/2611.22552}},
}

@misc{chudnovsky2025tree,
  author       = {Chudnovsky, M. and Codsi, J. and Lokshtanov, D. and Milani{\v{c}}, M. and
                  Sivashankar, V.},
  title        = {Tree independence number {V}. {Walls} and claws},
  year         = {2025},
  howpublished = {Manuscript available at \url{https://arxiv.org/abs/2501.14658v2}},
}

@misc{nikabadi2026inducedIV,
  author       = {Nikabadi, A. and Rz{\k{a}}{\.z}ewski, P.},
  title        = {Induced packing treewidth {IV}. {Finding} sparse induced subgraphs},
  year         = {2026},
  howpublished = {Manuscript available at \url{https://arxiv.org/abs/2612.26707}},
}

@article{chudnovsky2026PC,
  author       = {Chudnovsky, M. and Hajebi, S. and Lokshtanov, D. and Spirkl, S.},
  title        = {Tree independence number {II}. {Three}-path-configurations},
  journal      = {J. Combin. Theory Ser. B},
  year         = {2026},
  volume       = {176},
  pages        = {74--96},
  doi          = {10.1016/j.jctb.2025.08.003},
}

@misc{chudnovsky2025treewidth,
  author       = {Chudnovsky, M. and E~S, A. and Lokshtanov, D.},
  title        = {{(Treewidth, clique)}-boundedness and poly-logarithmic tree-independence},
  year         = {2025},
  howpublished = {Manuscript available at \url{https://arxiv.org/abs/2510.15074}},
}

@misc{chudnovskytree,
  author       = {Chudnovsky, M. and Codsi, J. and E~S, A. and Lokshtanov, D.},
  title        = {Tree independence {IX}. {A} trichotomy for excluded induced minors},
  year         = {2026},
  howpublished = {Manuscript available at \url{https://arxiv.org/abs/2607.12090v2}},
}

@misc{ABBT,
  author       = {Alecu, B. and Bonnet, {\'E}. and Bureo Villafana, P. and Trotignon, N.},
  title        = {Every graph is essential to large treewidth},
  year         = {2025},
  howpublished = {Manuscript available at \url{https://arxiv.org/abs/2502.14775v3}},
}

@misc{CHKTW,
  author       = {Chudnovsky, M. and Hatzel, M. and Korhonen, T. and Trotignon, N. and
                  Wiederrecht, S.},
  title        = {Unavoidable induced subgraphs in graphs with complete bipartite induced minors},
  year         = {2025},
  howpublished = {Manuscript available at \url{https://arxiv.org/abs/2405.01879v2}},
}

@misc{bdh,
  author       = {Bonnet, {\'E}. and Duhamel, B. and Hickingbotham, R.},
  title        = {Excluding a forest induced minor},
  year         = {2025},
  howpublished = {Manuscript available at \url{https://arxiv.org/abs/2512.01857v1}},
}

@misc{chmw,
  author       = {Choi, M. and Hilaire, C. and Milani{\v{c}}, M. and Wiederrecht, S.},
  title        = {Excluding an induced wheel minor in graphs without large induced stars},
  year         = {2025},
  howpublished = {Manuscript available at \url{https://arxiv.org/abs/2506.08829v1}},
}

@book{diestel2017graph,
  author       = {Diestel, R.},
  title        = {Graph theory},
  year         = {2017},
  volume       = {173},
  edition      = {5th},
  series       = {Graduate Texts in Mathematics},
  publisher    = {Springer-Verlag},
  address      = {Berlin, Heidelberg},
  doi          = {10.1007/978-3-662-53622-3},
  isbn         = {978-3-662-53621-6},
}

@inproceedings{yolov2018minor,
  author       = {Yolov, N.},
  title        = {Minor-matching hypertree width},
  booktitle    = {Proceedings of the 29th Annual {ACM-SIAM} Symposium on Discrete Algorithms
                  ({SODA} 2018)},
  year         = {2018},
  pages        = {219--233},
  publisher    = {SIAM},
  doi          = {10.1137/1.9781611975031.16},
}

@article{DBLP:journals/jctb/DallardMS24a,
  author       = {Dallard, C. and Milani{\v{c}}, M. and {\v{S}}torgel, K.},
  title        = {Treewidth versus clique number. {III}. {Tree}-independence number of graphs with
                  a forbidden structure},
  journal      = {J. Combin. Theory Ser. B},
  year         = {2024},
  volume       = {167},
  pages        = {338--391},
  doi          = {10.1016/j.jctb.2024.03.005},
}

@article{dallard2024treewidthII,
  author       = {Dallard, C. and Milani{\v{c}}, M. and {\v{S}}torgel, K.},
  title        = {Treewidth versus clique number. {II}. {Tree}-independence number},
  journal      = {J. Combin. Theory Ser. B},
  year         = {2024},
  volume       = {164},
  pages        = {404--442},
}

@article{st,
  author       = {Sintiari, N. L. D. and Trotignon, N.},
  title        = {{(Theta, triangle)}-free and (even hole, {$K_4$})-free graphs. {Part~1}: Layered
                  wheels},
  journal      = {J. Graph Theory},
  year         = {2021},
  volume       = {97},
  pages        = {475--509},
  doi          = {10.1002/jgt.22666},
}

@article{Chudnovsky2026Inducedseed,
  author       = {Chudnovsky, M. and Hajebi, S. and Spirkl, S.},
  title        = {Induced subgraphs and tree decompositions {XVIII}. {Obstructions} to bounded
                  pathwidth},
  journal      = {Adv. Comb.},
  year         = {2026},
  note         = {Paper No.~8},
  doi          = {10.19086/aic.2026.8},
}

\end{document}